\documentclass[10pt]{article}

\usepackage{amsmath,amsthm,amscd,latexsym}
\usepackage{amsfonts,pdfsync,color,graphicx}
\usepackage[psamsfonts]{amssymb}
\usepackage{epsfig}
\usepackage{color}
\usepackage[noadjust]{cite}
\usepackage{accents}

\usepackage{listings}
\usepackage{multicol}
\usepackage{float}
\usepackage{hyperref}
\hypersetup{hidelinks}
\usepackage{tikz-cd}
\usepackage{subfigure}

\usepackage{listings}

\usepackage[a4paper,margin=2cm]{geometry}

\newtheoremstyle{mystyle}               % Name
{}                % Space above
{}                % Space below
{}        % Body font
{}                % Indent amount
{\bfseries \itshape}       % Theorem head font
{.}      % Punctuation after theorem head
{ }      % Space after theorem head, ' ', or \newline
{}       % Theorem head spec

\newtheorem{theorem}{Theorem}[section]

\newtheorem{lemma}[theorem]{Lemma} 
\newtheorem{corollary}[theorem]{Corollary}
\theoremstyle{definition}
\newtheorem{definition}[theorem]{Definition}
\newtheorem{example}[theorem]{Example}	
	
\theoremstyle{mystyle}
\newtheorem{remark}[theorem]{Remark}
\numberwithin{equation}{section}
\newtheorem{notation}[theorem]{Notation}
\title{A Dirac delta approach to nonlocal boundary value problems for functional differential equations: Green's functions, spectra and constant sign}
\date{ }
\author{Alberto Cabada, Paula Cambeses-Franco and Luc{\' i}a L\'opez-Somoza\\
		$^1$ CITMAga, 15782, Santiago de Compostela, Galicia, Spain\\
		$^2$ Departamento de Estatística, Análise Matemática e Optimización\\
		Facultade de Matem\'aticas, Universidade de Santiago de Com\-pos\-te\-la, Spain.\\
		alberto.cabada@usc.es; paula.cambeses.franco@usc.es; lucia.lopez.somoza@usc.es}
\begin{document}
	\maketitle
	\begin{abstract}
		We prove that, after extending the solution by zero, every linear boundary value problem for an $n$-th order functional differential equation with deviating arguments and general linear nonlocal conditions is equivalent to an initial (or final) problem whose right-hand side carries $n$ Dirac delta terms with explicit coefficients, so that the boundary conditions enter only through these coefficients. This also holds when the deviating arguments act on the derivatives of the unknown and fix the corresponding endpoint. Two consequences follow. First, the Green's function of the nonlocal problem is obtained from that of the reference problem through an $n\times n$ linear system, without auxiliary functions, and the fundamental solutions of the equation are explicit combinations of the derivatives of the reference Green's function with respect to its second variable. Second, for retarded (respectively, advanced) arguments taking values in the interval, the spectrum of any nonlocal problem, also with finite-rank perturbations such as point evaluations or integral terms, is the zero set of an explicit entire function. Combined with a recent characterization of the constant sign of the Green's functions of $(n-k,k)$ problems, this gives the exact endpoints of the corresponding regions for all $k$ at once, from the leading principal minors of a single matrix. Unlike for ordinary differential equations, the eigenvalues of the initial and final problems may be finite and determine these regions, as we show with a pantograph-type equation and a fourth-order equation with a point term.

	\end{abstract}

	\noindent{\bf AMS Subject Classifications:}  34K06, 34K08, 34K10, 34B05, 34B10, 34B27, 46F10.

	\noindent{\bf Keywords:} Green’s function, nonlocal boundary conditions, functional differential equations, Dirac delta distribution, spectrum, constant sign.

	\section{Introduction}
Functional differential equations with deviating arguments describe processes whose evolution at a given time depends on the state at other times, as in population dynamics or viscoelasticity \cite{buedo2024boundary, karakoc2018oscillation, liu1999global, cabada2025reflection}. When these equations are considered on a bounded interval, nonlocal boundary conditions are of increasing interest: they relate the values of the solution at the endpoints to its values at interior points or to integral quantities, and thus describe systems whose boundary behavior depends on global information. Linear problems of this type are studied through their Green's functions, whose explicit expression and sign, together with the spectrum of the problem, are basic tools in the study of related nonlinear problems.
%Boundary value problems for functional differential equations with deviating arguments appear, for instance, in population dynamics and viscoelasticity \cite{buedo2024boundary, karakoc2018oscillation, liu1999global, cabada2025reflection}., where the evolution of the system depends on past values of the state.
%Functional differential equations play a central role in modern analysis, as they enable the study of systems whose evolution depends not only on the present state but also on past or distributed temporal information. This feature makes them particularly valuable in areas such as population dynamics and viscoelasticity, turning their analysis into an active and growing field of research \cite{buedo2024boundary, karakoc2018oscillation, liu1999global, cabada2025reflection}.
%In addition to the functional nature of the equations, nonlocal boundary conditions are of increasing interest. These conditions allow the modeling of systems where the boundary behavior depends on global information or on values taken at interior points of the domain. 
For ordinary differential equations, the Green's function of a nonlocal problem can be obtained from that of a local one (see \cite{WebbInfante2009, cabada2021green, cabada2024explicit}). For functional differential equations, linear boundary value problems with general linear conditions have a well-developed theory, mainly focused on their solvability. In the framework of \cite{MR2319815, AzbelevRakhmatullina1996}, the Green operator of the problem is expressed in terms of the Cauchy operator and a fundamental system $X$, and unique solvability is equivalent to $\det \ell X\neq 0$, where $\ell$ is the vector of boundary functionals. Kiguradze and P\r{u}\v{z}a \cite{KiguradzePuza1997, KiguradzePuza2003} and Hakl \cite{Hakl1999} obtained Fredholm-type results and effective solvability criteria for equations with deviating arguments. More recently, Ront\'o \cite{Ronto2027} reduced a wide class of these problems to initial value problems for equations with a finite-dimensional perturbation, by means of a substitution that depends on an auxiliary function. In all these works, the fundamental system or the auxiliary function has to be determined separately.

In this paper we follow a related, distributional approach. Extending the solution by zero and encoding the boundary conditions as Dirac delta distributions concentrated at the endpoints, we show that a functional problem with arbitrary linear, possibly nonlocal, boundary conditions is equivalent to an initial, final or periodic problem, whose Green's function is usually explicitly computable. The Green's function of the original problem is then obtained from that of this reference problem by solving an $n \times n$ linear system. The main difference with the previous works is that neither an auxiliary function nor a separate computation of a fundamental system is needed. Indeed, the coefficients of the delta terms are explicit, also when the deviating arguments act on the derivatives of the unknown, and the fundamental solutions are given by the derivatives of the reference Green's function with respect to its second variable. Therefore, the Green's function of the nonlocal problem depends only on the Green's function of the reference problem. Transforming the initial data into Dirac delta terms is a classical idea for Cauchy problems \cite{MR268497}. The novelty here is to apply it to the boundary value problem itself, with arbitrary nonlocal conditions and deviating arguments acting on the derivatives of the unknown.

This approach has several consequences. First, it provides explicit and implicit relations between Green's functions related to the same functional operator under different boundary conditions, which can be exploited to derive criteria ensuring the preservation of a constant sign, following a line of reasoning similar to that developed in \cite{MR4654441, MR4895303}. Second, it allows us to characterize the spectrum of the problem as the zero set of an explicit entire function. This is useful for establishing the existence of solutions to nonlinear problems, since many topological methods and degree theory approaches rely on the invertibility of certain operators \cite{MR816732, MR525202}, and also for determining the regions where the Green's function has constant sign, whose endpoints are often given by eigenvalues of related problems \cite{MR3690173, MR4840119}. In fact, our approach provides these eigenvalues exactly, and not only estimates of them. Finally, it offers a direct way of dealing with interior conditions, which arise when additional information is prescribed at intermediate points of the domain, as in control processes, multipoint boundary value problems and systems with internal constraints \cite{MR2869800}.

For ordinary differential equations, some of these results are known \cite{WebbInfante2009, cabada2021green, cabada2024explicit} and others reduce to classical facts, but their extension to the functional case is not immediate. The fundamental system is in general not known explicitly, and when the deviating arguments act on the derivatives of the unknown, the delta terms are obtained through a change of variables, with coefficients that depend on these arguments. Moreover, unlike for ordinary differential equations, the initial and final problems may have eigenvalues, and we will see in Section~\ref{signo} that this affects the sign of the Green's functions.

The main contributions of this paper can be summarized as follows.
\begin{enumerate}
	\item For an $n$-th order operator with deviating arguments and finite-rank perturbations, we prove that a problem with arbitrary linear, possibly nonlocal, boundary conditions is equivalent, in the sense of distributions, to an initial (final, periodic) problem with Dirac delta terms at the endpoints (Theorems \ref{equivalenciainicial}, \ref{equivalenciafinal} and \ref{equivalenciaperiodico}). The coefficients of these terms are given explicitly, also when the deviating arguments act on the derivatives of the unknown. For ordinary differential equations, this provides a direct alternative derivation of the results in \cite{cabada2021green}.
	\item As a consequence, the Green's function of the nonlocal problem is given explicitly in terms of that of the reference problem alone and the inverse of an $n \times n$ matrix, without auxiliary functions (Theorems \ref{greeninicial}, \ref{greenfinal} and \ref{greenperiodico}). We also obtain implicit relations between both Green's functions (Section \ref{implicito}) and an expression of the fundamental solutions of the equation in terms of the derivatives of the reference Green's function (Section \ref{fundamental}).
	\item The spectrum of the nonlocal problem is the zero set of an explicit entire function whenever the reference problem has empty spectrum, which we prove to be the case when the deviating arguments are retarded (advanced) and take values in $I$ (Lemma \ref{espectrovacio}). Finite-rank perturbations, such as point evaluations or integral terms, may produce eigenvalues of the initial problem; even in this case, the spectrum is the zero set of an $(n+l) \times (n+l)$ determinant built from the Green's function of the initial problem without these perturbations (Theorem \ref{teoremaespectral}).
	\item Combining this with a recent result of Labovskiy \cite{MR4840119}, which reduces the constant sign of the Green's functions of $(n-k,k)$ functional problems to the knowledge of three eigenvalues of auxiliary problems, we obtain these eigenvalues exactly: each of them is the first positive zero of a determinant computed from the Green's function of the initial problem (Theorem \ref{thm:511-main}). Since all these determinants are minors of the same matrix, the constant sign regions of all the $(n-k,k)$ problems, $k=1,\ldots,n-1$, are obtained at once (Corollary \ref{cor:511-volterra}). In \cite{MR4840119}, these eigenvalues are characterized as inverses of spectral radii of compact operators and estimated by means of integral inequalities.
	\item We present two examples showing that, unlike for ordinary differential equations, the eigenvalue of the final problem may be finite and determine the constant sign region for retarded equations, and so may the eigenvalue of the initial problem when point evaluations are present (Examples \ref{ex:511-pantograph} and \ref{ex:511-point}).
	\item The method recovers, in a few lines, known results from \cite{cabada2021green, MR4654441, MR2869800}, and yields new ones, such as a direct relation between the initial and periodic Green's functions of an equation with reflection and piecewise constant arguments (Example \ref{ex216}).
\end{enumerate}

The paper is organized as follows. In Section~\ref{funcional}, we prove the equivalence between the nonlocal problem and the initial, final and periodic problems with Dirac delta terms, and we derive explicit and implicit expressions of the Green's function, which we illustrate with several examples. Section~\ref{fundamental} is devoted to the fundamental solutions of the equation, and Section~\ref{interior} to problems with interior conditions. In Section~\ref{spectra}, we characterize the spectrum of the nonlocal problem, and in Section~\ref{signo} we use this characterization to obtain exactly the three eigenvalues to which \cite{MR4840119} reduces the constant sign of the Green's functions of $(n-k,k)$ problems. Some concluding remarks close the paper.

\section{Functional differential equations with nonlocal boundary conditions}
\label{funcional}
In this section, we consider a new and more general framework than the one introduced in \cite{cabada2021green} in order to study $n$-th order linear differential equations with nonlocal boundary conditions. Our approach is not only applicable to linear ordinary differential equations but also provides a suitable framework for the analysis of functional differential equations.

We begin by studying the following nonlocal problem:
 \begin{equation}
 	\left\{
 	\begin{aligned}
 		K_n u(t)+\sum_{k=1}^l \gamma_k(t) \mathcal{C}_k(u) &= \sigma(t), \quad && t \in I := [a, b], \\
 		V_{i+1}(u) &= \mathcal{N}_i(u), \quad && i = 0, \ldots, n-1,
 	\end{aligned}
 	\right.
 	\label{proprin1}
 \end{equation}
 along with the two-point boundary value conditions
 \begin{equation}
 	V_{i+1}(u) = \sum_{j=0}^{n-1}{\left(\alpha^{i+1}_{j}u^{(j)}(a)+\beta^{i+1}_{j}u^{(j)}(b) \right)}, \quad i = 0, \ldots, n-1,
 	\label{defv}
 \end{equation}
 where
 \begin{equation}
 	\label{defk}
 	K_n u(t) := u^{(n)}(t)+a_1(t)u^{(n-1)}(\eta_1(t))+ \cdots+ a_{n-1}(t)u'(\eta_{n-1}(t))+a_{n}(t)u(\eta_n(t)), \, t\in I,
 \end{equation}
 with $\alpha^{i}_{j}$ and $\beta^{i}_{j}$ real constants for every $i=1, \ldots, n$ and $j=0, \ldots, n-1$, $\sigma \in L^{1}(I)$, and $a_k \in \mathcal{C}^{n-k}(I)$ for every $k=1, \ldots, n$. 
 
 Throughout the paper, and in order to lighten the notation, we adopt the convention $\eta_0(t)=t$ and $a_0=1$, so that \eqref{defk} reads
 \begin{equation*}
 	\label{defk-compact}
 	K_n u(t) = \sum_{k=0}^{n} a_k(t)\,u^{(n-k)}\bigl(\eta_k(t)\bigr),
 	\qquad t\in I.
 \end{equation*}
 Furthermore, for every $q=0, \ldots, n-1$, we define  $I_q:=\eta_q(I)$, where $ \eta_q:I\longrightarrow I_q$ is assumed to be a $C^{n-q+1}$-diffeomorphism. That is, $\eta_q \in C^{n-q+1}$ and $ \eta_q'(t)\neq 0$, for all $t \in I$.
We also assume that $\eta_n:I \rightarrow I$ is measurable and $I_q \subset I$ for $q=0, \ldots, n-1$, so that all the compositions are well defined. In particular, if $\eta_q(a)=a$ (respectively, $\eta_q(b)=b$), the condition $I_q \subset I$ forces $\eta_q$ to be increasing, and then $I_q=[a,\eta_q(b)]$ (respectively, $I_q=[\eta_q(a),b]$).

We look for solutions $u\in W^{n,1}(I)$. Since $u\in AC^{n-1}(I)$ and $u^{(n)}\in L^1(I)$, it follows that
 \begin{equation*}
 u^{(i)}(t),
 \qquad
 i=0,\ldots,n-1,
 \end{equation*}
 is well defined for every $t\in I$.

 %Finally, $\mathcal{C}_k:W^{n,1}(I) \rightarrow \mathbb{R}$ and $\mathcal{N}_i:W^{n,1}(I) \rightarrow \mathbb{R}$ are linear continuous operators and $\gamma_k \in L^1(I)$ for all $i=0, \ldots, n-1$ and $k=1, \ldots, l$. We assume that each $\mathcal{C}_k(u)$ depends only on $u$ and its derivatives up to order $n-1$.
Finally, $\gamma_k\in L^1(I)$, $k=1,\ldots,l$, and the functionals $\mathcal{C}_k$ and $\mathcal{N}_i$ are linear and continuous with respect to the norm of $C^{n-1}(I)$, that is, by the Riesz representation theorem, of the form
\begin{equation}\label{formafuncional}
	\Phi(u)=\sum_{j=0}^{n-1}\int_I u^{(j)}\,\mathrm{d}\mu_j,
\end{equation}
with $\mu_0,\ldots,\mu_{n-1}$ finite signed Borel measures on $I$. This includes multipoint and integral conditions, and allows us to apply these functionals to Green's functions $G(\cdot,s)$, which are not in $W^{n,1}(I)$ but whose derivatives with respect to $t$ up to order $n-1$ are bounded on $I$ and continuous on $I\setminus\{s\}$: $\Phi(G(\cdot,s))$ is defined for a.e. $s\in I$ and, by Fubini's theorem,
\begin{equation}\label{intercambio}
	\Phi\Big(\int_a^b G(\cdot,s)\,\sigma(s)\,\mathrm{d}s\Big)=\int_a^b \Phi\big(G(\cdot,s)\big)\,\sigma(s)\,\mathrm{d}s, \qquad \sigma\in L^1(I).
\end{equation}

 \begin{notation}\label{notacionlimites}
 	For any function $u$ that is discontinuous at the boundaries of the interval $I$, the notations $u(a)$ and $u(b)$ shall strictly denote the respective one-sided limits:
 	\begin{equation*}
 		u(a):=u(a^+) \quad \text{and} \quad u(b):=u(b^-).
 	\end{equation*}
 \end{notation}

 \subsection{A relation between nonlocal boundary value problems and initial, final, and periodic problems}
In this subsection, we establish a distributional equivalence between boundary value problems with possibly nonlocal conditions and homogeneous initial, final, or periodic problems. 
\subsubsection{Initial Problem}
To begin the analysis, we consider the corresponding initial problem of \eqref{proprin1}, that is,
\begin{equation}
	\left\{
	\begin{aligned}
		K_nu(t)
		+
		\sum_{k=1}^{l}
		\gamma_k(t)\mathcal{C}_k(u)
		&=
		\sigma(t),
		&&t\in I,
		\\
		u^{(i)}(a)
		&=
		D_i(u),
		&&i=0,\ldots,n-1,
	\end{aligned}
	\right.
	\label{inicialnolocalfuncional}
\end{equation}
where $D_i$ are linear functionals of the form \eqref{formafuncional}.

Our objective is to prove that the above problem is equivalent, in the sense of distributions, to another problem with homogeneous initial conditions.

To formulate that problem in the distributional setting, let $J_a=(a-\varepsilon,b)$, where $\varepsilon>0$, and let $\mathcal{D}(J_a):=C_c^\infty(J_a)$ be the usual space of test functions.
Every $\varphi\in \mathcal{D}(J_a)$ vanishes in a neighbourhood of
$b$. Therefore, $\varphi^{(r)}(b)=0$ for all $r \geq 0$.

On the other hand, since $a$ is an interior point of $J_a$, the values $\varphi(a),\varphi'(a),\ldots$ are not required to vanish.

It is well known that, for every $r\geq0$, the $r$-th derivative of the Dirac
distribution supported at $a$ is defined by
\begin{equation*}
	\left\langle
	\delta_a^{(r)},\varphi
	\right\rangle
	=
	(-1)^r\varphi^{(r)}(a),
	\qquad
	\varphi\in \mathcal{D}(J_a).
	\label{diracdefinition}
\end{equation*}

To represent the initial conditions distributionally, we extend $u$ by zero to the left of $a$. We denote this extension by $\widetilde{u}$:
\begin{equation*}
	\widetilde{u}(t)
	=
	\begin{cases}
		0,
		& a-\varepsilon<t<a,
		\\
		u(t),
		& a\leq t<b.
	\end{cases}
	\label{extensionzero}
\end{equation*}
\begin{remark}
	Throughout this paper, we use the notation $\widetilde{u}$ to denote an extension of $u$ by zero outside the interval $I$, not necessarily to the interval $J_a$. The underlying extension interval will be specified whenever needed.
\end{remark}
The functions $\sigma$ and $\gamma_k$ will also be identified
with their extensions by zero from $I$ to $J_a$, and therefore with the corresponding regular distributions in $\mathcal{D}'(J_a)$.

For $u\in W^{n,1}(I)$, we define the distributional realization $K_n^{\mathcal{D}}u$ of $K_nu$ as follows.
\begin{definition}
	\label{defKD}
	Let $u \in W^{n,1}(I)$ and $\varphi\in \mathcal{D}(J_a)$. For $j=1,\ldots,n$, let
	\begin{equation*}
		\xi_{n-j}(s):=\frac{a_{n-j}\bigl(\eta_{n-j}^{-1}(s)\bigr)\varphi\bigl(\eta_{n-j}^{-1}(s)\bigr)}{\eta_{n-j}'\bigl(\eta_{n-j}^{-1}(s)\bigr)}, \qquad s \in I_{n-j},
	\end{equation*}
	and
	\begin{equation}
		\left\langle \mathcal{T}_ju,\varphi \right\rangle:=(-1)^j\int_{\eta_{n-j}(a)}^{\eta_{n-j}(b)} u(s)\,\xi_{n-j}^{(j)}(s)\,ds.
		\label{Tjdefinition2}
	\end{equation}
	Moreover, let $\mathcal{T}_0u$ be the regular distribution associated with $a_n(t)u(\eta_n(t))$, extended by zero outside $I$. We define
	\begin{equation*}
		K_n^{\mathcal{D}}u:=\sum_{j=0}^{n}\mathcal{T}_ju.
	\end{equation*}
\end{definition}
Since $a_{n-j} \in C^j(I)$ and $\eta_{n-j}\in C^{j+1}$, the function $\xi_{n-j}$ is of class $C^j$ and it only depends on the values of $\varphi$ on $I$, so $\mathcal{T}_ju$ is a distribution of order at most $j$ on $J_a$. Formally, $\mathcal{T}_ju$ corresponds to the term $a_{n-j}(t)\widetilde{u}^{(j)}(\eta_{n-j}(t))$, and \eqref{Tjdefinition2} is obtained from it by means of the change of variables $s=\eta_{n-j}(t)$, whose Jacobian is $1/\eta_{n-j}'(\eta_{n-j}^{-1}(s))$. In particular, since $\eta_0(t)=t$ and $a_0=1$, $\mathcal{T}_nu$ is the $n$-th distributional derivative of $\widetilde{u}$.

For $q=0,\ldots,n-1$, we need to introduce the operator
\begin{equation*}
	\Theta_q
	:=
	\frac{1}{\eta_q'(t)}
	\frac{d}{dt}
	\label{Lq}
\end{equation*}
and the function
\begin{equation*}
	f_q(t)
	:=
	\frac{a_q(t)}{\eta_q'(t)}.
	\label{fq}
\end{equation*}

For every $m\geq0$, we denote by $B_{m,r}^{(q)}$, $r=0, \ldots, m$  the coefficients uniquely determined by
\begin{equation*}
	\Theta_q^m\bigl(f_q\varphi\bigr)
	:=
	\sum_{r=0}^{m}
	B_{m,r}^{(q)}(t)\varphi^{(r)}(t),
	\qquad
	\varphi\in D(J_a).
	\label{Bdefinition}
\end{equation*}
The recurrence satisfied by these coefficients will be derived in the proof of Theorem \ref{equivalenciainicial}.

We understand $\Theta_q^m$ to be the $m$-fold composition of $\Theta_q$ and that $\Theta_q^0(\phi):=\phi$.

For $j=1,\ldots,n$, $i=0,\ldots,j-1$ and $r=0,\ldots,j-1-i$, we define
\begin{equation}
	\Gamma_{i,j,r}(a)
	:=
	(-1)^{j-1-i-r}
	B_{j-1-i,r}^{(n-j)}(a).
	\label{Gamma}
\end{equation}

With this notation, we consider the distributional problem
\begin{equation}
	\left\{
	\begin{aligned}
		K_n^{\mathcal{D}}u
		+
		\sum_{k=1}^{l}
		\gamma_k(t)\mathcal{C}_k(u)
		&=
		\sigma(t)
		+
		\sum_{j=1}^{n}
		\sum_{i=0}^{j-1}
		\sum_{r=0}^{j-1-i}
		\Gamma_{i,j,r}(a)
		D_i(u)\delta_a^{(r)},
		&&\text{in }\mathcal{D}'(J_a),
		\\
		u^{(i)}(a^-)
		&=
		0,
		&&i=0,\ldots,n-1.
	\end{aligned}
	\right.
	\label{inicialfuncionalarriba}
\end{equation}
We now establish the equivalence between the classical and the distributional formulations.
Here and in the sequel, we say that a problem of the form \eqref{inicialnolocalfuncional} is equivalent, in the distributional sense, to a problem of the form \eqref{inicialfuncionalarriba} if, for every $u\in W^{n,1}(I)$, $u$ solves \eqref{inicialnolocalfuncional} if and only if its extension by zero $\tilde u$ solves \eqref{inicialfuncionalarriba} in $\mathcal{D}'(\mathbb{R})$.
\begin{theorem}
	\label{equivalenciainicial}
	Assume that, for $j=1, \ldots, n-1$, $\eta_j(a)=a$. Then $u \in W^{n,1}(I)$ is a solution of \eqref{inicialnolocalfuncional} if and only if its extension by zero $\widetilde{u}$ satisfies \eqref{inicialfuncionalarriba}.
\end{theorem}

\begin{proof}
	We first prove that the extension of every solution of
	\eqref{inicialnolocalfuncional} satisfies
	\eqref{inicialfuncionalarriba}.
	
	Let $\varphi\in \mathcal{D}(J_a)$, let $j\in\{1,\ldots,n\}$ and let $\xi_{n-j}$ be the function introduced in Definition \ref{defKD}.
	
	Integrating by parts $j$ times in \eqref{Tjdefinition2}, we obtain
	\begin{equation}
		\begin{aligned}
			(-1)^j
			\int_{\eta_{n-j}(a)}^{\eta_{n-j}(b)}
			u(s)\xi_{n-j}^{(j)}(s)\,ds			
			&=
			\int_{\eta_{n-j}(a)}^{\eta_{n-j}(b)}
			u^{(j)}(s)\xi_{n-j}(s)\,ds \\
			& \quad -
			\sum_{i=0}^{j-1}
			(-1)^{j-1-i}
			\left[
			u^{(i)}(s)
			\xi_{n-j}^{(j-1-i)}(s)
			\right]_
			{s=\eta_{n-j}(a)}^{s=\eta_{n-j}(b)}.
		\end{aligned}
		\label{integrationbyparts-general}
	\end{equation}
	Since $\varphi$ vanishes in a neighbourhood of $b$, the
	function $\varphi\circ\eta_{n-j}^{-1}$ vanishes in a neighbourhood of $\eta_{n-j}(b)$. Consequently,
	\begin{equation*}
	\xi_{n-j}^{(r)}
	\bigl(\eta_{n-j}(b)\bigr)
	=
	0,
	\qquad
	r\geq0.
	\end{equation*}
	Hence, the boundary terms at $\eta_{n-j}(b)$ vanish, and
	\eqref{integrationbyparts-general} becomes
	\begin{equation}
		\begin{aligned}
			\left\langle
			\mathcal{T}_ju,\varphi
			\right\rangle=
			\int_{\eta_{n-j}(a)}^{\eta_{n-j}(b)}
			u^{(j)}(s)\xi_{n-j}(s)\,ds
			+
			\sum_{i=0}^{j-1}
			(-1)^{j-1-i}
			u^{(i)}
			\bigl(\eta_{n-j}(a)\bigr)
			\xi_{n-j}^{(j-1-i)}
			\bigl(\eta_{n-j}(a)\bigr).
		\end{aligned}
		\label{integrationbyparts-left}
	\end{equation}
	In the first term on the right-hand side, we perform the change of variables
	\begin{equation*}
	s=\eta_{n-j}(t),
	\qquad
	ds=\eta_{n-j}'(t)\,dt.
	\end{equation*}
	Using the definition of $\xi_{n-j}$, we obtain
	\begin{equation}
		\begin{aligned}
			\int_{\eta_{n-j}(a)}^{\eta_{n-j}(b)}
			u^{(j)}(s)\xi_{n-j}(s)\,ds
			=
			\int_a^b
			a_{n-j}(t)
			u^{(j)}\bigl(\eta_{n-j}(t)\bigr)
			\varphi(t)\,dt.
		\end{aligned}
		\label{regularpart}
	\end{equation}
	We now express the derivatives of $\xi_{n-j}$ in terms of the original variable $t$. Since $s=\eta_{n-j}(t)$, the chain rule gives
	\begin{equation*}
		\frac{d}{ds}
		=
		\frac{1}{\eta_{n-j}'(t)}
		\frac{d}{dt}
		=
		\Theta_{n-j}.
		\label{derivative-change}
	\end{equation*}
	Moreover,
	\begin{equation*}
		\begin{aligned}
			\xi_{n-j}
			\bigl(\eta_{n-j}(t)\bigr)=
			\frac{a_{n-j}(t)}
			{\eta_{n-j}'(t)}
			\varphi(t)=
			f_{n-j}(t)\varphi(t).
		\end{aligned}
		\label{xi-composition}
	\end{equation*}
	Therefore, for every $m\geq0$,
	\begin{equation*}
		\xi_{n-j}^{(m)}
		\bigl(\eta_{n-j}(t)\bigr)
		=
		\Theta_{n-j}^{m}
		\bigl(f_{n-j}\varphi\bigr)(t).
		\label{xiderivative}
	\end{equation*}
	In particular,
	\begin{equation}
		\xi_{n-j}^{(m)}
		\bigl(\eta_{n-j}(a)\bigr)
		=
		\left[
		\Theta_{n-j}^{m}
		\bigl(f_{n-j}\varphi\bigr)
		\right]_{t=a}.
		\label{xiderivative-a}
	\end{equation}
	
	We next derive the expansion of $\Theta_q^m(f_q\varphi)$ in terms of the derivatives of $\varphi$. Repeated application of the product rule gives
	\begin{equation}
		\Theta_q^m(f_q\varphi)
		=
		\sum_{r=0}^{m}
		B_{m,r}^{(q)}(t)\varphi^{(r)}(t).
		\label{Bexpansion-proof}
	\end{equation}
	The coefficients $B_{m,r}^{(q)}$ depend only on $a_q, a_q', \ldots, a_q^{(m-r)}$ and $\eta_q', \eta_q'', \ldots, \eta_q^{(m-r+1)}$, as follows by induction from the recurrence below.
	
	For $m=0$, we have
	\begin{equation*}
	\Theta_q^0(f_q\varphi)
	=
	f_q\varphi,
	\end{equation*}
	and hence
	\begin{equation*}
		B_{0,0}^{(q)}
		=
		f_q
		=
		\frac{a_q}{\eta_q'}.
		\label{Binitial}
	\end{equation*}
	Assume that \eqref{Bexpansion-proof} holds for some $m\geq0$.
	Applying $\Theta_q$ once more, we obtain
	\begin{equation*}
		\begin{aligned}
			\Theta_q^{m+1}(f_q\varphi)
			=
			\frac{1}{\eta_q'}
			\frac{d}{dt}
			\left(
			\sum_{r=0}^{m}
			B_{m,r}^{(q)}
			\varphi^{(r)}
			\right)=
			\sum_{r=0}^{m}
			\frac{1}{\eta_q'}
			\frac{dB_{m,r}^{(q)}}{dt}
			\varphi^{(r)}
			+
			\sum_{r=0}^{m}
			\frac{1}{\eta_q'}
			B_{m,r}^{(q)}
			\varphi^{(r+1)}.
		\end{aligned}
		\label{Brecurrence-derivation}
	\end{equation*}
	Shifting the index in the second sum and collecting the
	coefficients of $\varphi^{(r)}$, we conclude that
	\begin{equation*}
		B_{m+1,r}^{(q)}
		=
		\frac{1}{\eta_q'}
		\frac{d}{dt}B_{m,r}^{(q)}
		+
		\frac{1}{\eta_q'}
		B_{m,r-1}^{(q)},
		\label{Brecurrence}
	\end{equation*}
	where we use the convention
	\begin{equation*}
		B_{m,r}^{(q)}=0
		\qquad
		\text{whenever }r<0\text{ or }r>m.
		\label{Bconvention}
	\end{equation*}
	Taking $m=j-1-i$ in \eqref{Bexpansion-proof}, it follows from
	\eqref{xiderivative-a} that
	\begin{equation}
		\begin{aligned}
			\xi_{n-j}^{(j-1-i)}
			\bigl(\eta_{n-j}(a)\bigr)
			=
			\sum_{r=0}^{j-1-i}
			B_{j-1-i,r}^{(n-j)}(a)
			\varphi^{(r)}(a).
		\end{aligned}
		\label{Bexpansion}
	\end{equation}
	Combining
	\eqref{integrationbyparts-left},
	\eqref{regularpart}, and
	\eqref{Bexpansion}, we obtain
	\begin{equation*}
		\begin{aligned}
			\left\langle
			\mathcal{T}_ju,\varphi
			\right\rangle
			&=
			\int_a^b
			a_{n-j}(t)
			u^{(j)}\bigl(\eta_{n-j}(t)\bigr)
			\varphi(t)\,dt
			\\
			&\quad
			+
			\sum_{i=0}^{j-1}
			\sum_{r=0}^{j-1-i}
			(-1)^{j-1-i}
			B_{j-1-i,r}^{(n-j)}(a)
			u^{(i)}
			\bigl(\eta_{n-j}(a)\bigr)
			\varphi^{(r)}(a).
		\end{aligned}
		\label{pairing-B}
	\end{equation*}
	By the definition of $\Gamma_{i,j,r}(a)$, we have
	\begin{equation*}
		(-1)^{j-1-i}
		B_{j-1-i,r}^{(n-j)}(a)
		=
		(-1)^r
		\Gamma_{i,j,r}(a).
		\label{B-Gamma-relation}
	\end{equation*}
	Moreover,
	\begin{equation*}
	\left\langle
	\delta_a^{(r)},\varphi
	\right\rangle
	=
	(-1)^r\varphi^{(r)}(a).
	\end{equation*}
	Therefore,
	\begin{equation}
		\begin{aligned}
			\left\langle
			\mathcal{T}_ju,\varphi
			\right\rangle
			=
			\int_a^b
			a_{n-j}(t)
			u^{(j)}\bigl(\eta_{n-j}(t)\bigr)
			\varphi(t)\,dt
			+
			\sum_{i=0}^{j-1}
			\sum_{r=0}^{j-1-i}
			\Gamma_{i,j,r}(a)
			u^{(i)}
			\bigl(\eta_{n-j}(a)\bigr)
			\left\langle
			\delta_a^{(r)},\varphi
			\right\rangle.
		\end{aligned}
		\label{pairing-dirac}
	\end{equation}
	Summing \eqref{pairing-dirac} over $j=1,\ldots,n$, and
	recalling that the term corresponding to $j=0$ produces no singular contribution, we obtain
	\begin{equation}
		\begin{aligned}
			\left\langle
			K_n^{\mathcal{D}}u,\varphi
			\right\rangle
			=
			\int_a^b
			K_nu(t)\varphi(t)\,dt
			+
			\sum_{j=1}^{n}
			\sum_{i=0}^{j-1}
			\sum_{r=0}^{j-1-i}
			\Gamma_{i,j,r}(a)
			u^{(i)}
			\bigl(\eta_{n-j}(a)\bigr)
			\left\langle
			\delta_a^{(r)},\varphi
			\right\rangle.
		\end{aligned}
		\label{Kn-general-identity}
	\end{equation}
	
	By hypothesis and taking into account that $u$ is a solution of \eqref{inicialnolocalfuncional},
	\begin{equation}
		u^{(i)}
		\bigl(\eta_{n-j}(a)\bigr)
		=
		D_i(u),
		\qquad
		j=1,\ldots,n,
		\quad
		i=0,\ldots,j-1.
		\label{eta-D}
	\end{equation}
	Substituting \eqref{eta-D} into
	\eqref{Kn-general-identity}, we obtain
	\begin{equation*}
		\begin{aligned}
			\left\langle
			K_n^{\mathcal{D}}u,\varphi
			\right\rangle
			=
			\int_a^b
			K_nu(t)\varphi(t)\,dt
			+
			\sum_{j=1}^{n}
			\sum_{i=0}^{j-1}
			\sum_{r=0}^{j-1-i}
			\Gamma_{i,j,r}(a)
			D_i(u)
			\left\langle
			\delta_a^{(r)},\varphi
			\right\rangle.
		\end{aligned}
		\label{Kn-D-identity}
	\end{equation*}
	Furthermore,
	\begin{equation*}
		\left\langle
		\gamma_k(t)\mathcal{C}_k(u),
		\varphi(t)
		\right\rangle
		=
		\mathcal{C}_k(u)
		\int_a^b
		\gamma_k(t)\varphi(t)\,dt.
		\label{functionalpairing}
	\end{equation*}
	Therefore,
	\begin{equation*}
		\begin{aligned}
			\left\langle
			K_n^{\mathcal{D}}u
			+
			\sum_{k=1}^{l}
			\gamma_k(t)\mathcal{C}_k(u),
			\varphi
			\right\rangle
			&=
			\int_a^b
			\left[
			K_nu(t)
			+
			\sum_{k=1}^{l}
			\gamma_k(t)\mathcal{C}_k(u)
			\right]
			\varphi(t)\,dt
			\\
			&\quad
			+
			\sum_{j=1}^{n}
			\sum_{i=0}^{j-1}
			\sum_{r=0}^{j-1-i}
			\Gamma_{i,j,r}(a)
			D_i(u)
			\left\langle
			\delta_a^{(r)},\varphi
			\right\rangle.
		\end{aligned}
		\label{fullpairing}
	\end{equation*}
	
	Since $u$ satisfies the differential equation in
	\eqref{inicialnolocalfuncional}, we have
	\begin{equation*}
	K_nu(t)
	+
	\sum_{k=1}^{l}
	\gamma_k(t)\mathcal{C}_k(u)
	=
	\sigma(t)
	\end{equation*}
	for almost every $t\in I$. Hence,
	\begin{equation*}
		\begin{aligned}
			\left\langle
			K_n^{\mathcal{D}}u
			+
			\sum_{k=1}^{l}
			\gamma_k(t)\mathcal{C}_k(u),
			\varphi
			\right\rangle
			=
			\left\langle
			\sigma,\varphi
			\right\rangle
			+
			\sum_{j=1}^{n}
			\sum_{i=0}^{j-1}
			\sum_{r=0}^{j-1-i}
			\Gamma_{i,j,r}(a)
			D_i(u)
			\left\langle
			\delta_a^{(r)},\varphi
			\right\rangle.
		\end{aligned}
		\label{direct-implication}
	\end{equation*}
	This proves the distributional equation in
	\eqref{inicialfuncionalarriba}.
	
	The conditions
	\begin{equation*}
	\widetilde{u}^{(i)}(a^-)=0,
	\qquad
	i=0,\ldots,n-1,
	\end{equation*}
	follow directly from the definition of the global zero extension $\widetilde{u}$. Therefore, $\widetilde{u}$ satisfies \eqref{inicialfuncionalarriba}.
	
	We now prove the converse implication. Assume now that $u$ satisfies
	\eqref{inicialfuncionalarriba} with $u \in W^{n,1}(I)$.
	
	Restricting the distributional equation to the open interval $(a,b)$, all the distributions supported at $a$ vanish.
	Hence,
	\begin{equation*}
	K_nu(t)
	+
	\sum_{k=1}^{l}
	\gamma_k(t)\mathcal{C}_k(u)
	=
	\sigma(t)
	\end{equation*}
	for almost every $t\in(a,b)$.
	
	It remains to prove that
	\begin{equation*}
	u^{(i)}(a)=D_i(u),
	\qquad
	i=0,\ldots,n-1.
	\end{equation*}
	Identity \eqref{Kn-general-identity}, together with the
	compatibility conditions $\eta_j(a)=a$ for $j=1, \ldots,n-1$, shows that
	the singular part of $K_n^{\mathcal{D}}u$ is
	\begin{equation*}
	\sum_{j=1}^{n}
	\sum_{i=0}^{j-1}
	\sum_{r=0}^{j-1-i}
	\Gamma_{i,j,r}(a)
	u^{(i)}(a)\delta_a^{(r)}.
	\end{equation*}
	On the other hand, the singular part prescribed by
	\eqref{inicialfuncionalarriba} is
	\begin{equation*}
	\sum_{j=1}^{n}
	\sum_{i=0}^{j-1}
	\sum_{r=0}^{j-1-i}
	\Gamma_{i,j,r}(a)
	D_i(u)\delta_a^{(r)}.
	\end{equation*}
	Subtracting both expressions, we obtain
	\begin{equation}
		\sum_{j=1}^{n}
		\sum_{i=0}^{j-1}
		\sum_{r=0}^{j-1-i}
		\Gamma_{i,j,r}(a)
		\bigl(
		u^{(i)}(a)-D_i(u)
		\bigr)
		\delta_a^{(r)}
		=
		0.
		\label{singularcomparison}
	\end{equation}
		We next examine the contribution of the highest-order term $u^{(n)}(t)$.
	Since $\eta_0(t)=t$ and $a_0(t)=1$, we have
	\begin{equation*}
		f_0(t)
		=
		1
		\qquad\text{and}\qquad
		\Theta_0
		=
		\frac{d}{dt}.
	\end{equation*}
	Therefore, $\Theta_0^m(f_0\varphi)=\varphi^{(m)}$ for every $m\geq0$, that is,
	\begin{equation*}
		B_{m,m}^{(0)}(t)
		=
		1
		\qquad\text{and}\qquad
		B_{m,r}^{(0)}(t)
		=
		0,
		\quad
		r<m.
	\end{equation*}
	Taking $m=n-1-i$, we deduce that
	\begin{equation*}
		\Gamma_{i,n,n-1-i}(a)
		=
		1,
		\qquad
		i=0,\ldots,n-1.
	\end{equation*}
	
	The distributions $\delta_a,\delta_a',\ldots,\delta_a^{(n-1)}$ are linearly independent. We may therefore compare their
	coefficients in \eqref{singularcomparison}.
	
	The coefficient of $\delta_a^{(n-1)}$ is
	\begin{equation*}
		u(a)-D_0(u),
	\end{equation*}
	so $u(a)=D_0(u)$.
	
	Next, the coefficient of $\delta_a^{(n-2)}$ contains
	\begin{equation*}
		u'(a)-D_1(u),
	\end{equation*}
	together with terms involving only
	\begin{equation*}
		u(a)-D_0(u),
	\end{equation*}
	which are already zero. Consequently, $u'(a)=D_1(u)$.
	
	Proceeding inductively, suppose that, for some $p\in\{1,\ldots,n-1\}$, we have
	\begin{equation*}
		u^{(q)}(a)=D_q(u),
		\qquad
		q=0,\ldots,p-1.
	\end{equation*}
	The coefficient of $\delta_a^{(n-1-p)}$ in \eqref{singularcomparison} contains the term
	\begin{equation*}
		u^{(p)}(a)-D_p(u).
	\end{equation*}
	All the remaining terms involve only differences of the form
	\begin{equation*}
		u^{(q)}(a)-D_q(u),
		\qquad
		q<p,
	\end{equation*}
	which vanish by the induction hypothesis. Hence, we conclude that $u^{(p)}(a)=D_p(u)$.

	By induction,
	\begin{equation*}
	u^{(i)}(a)=D_i(u),
	\qquad
	i=0,\ldots,n-1.
	\end{equation*}
	Thus, $u$ satisfies both the differential equation and the	nonlocal initial conditions in
	\eqref{inicialnolocalfuncional}. This completes the proof.
\end{proof}

\begin{lemma}
	\label{unicidad}
	Assume that, for $j=1, \ldots, n-1$, $\eta_j(a)=a$, and that Problem \eqref{inicialnolocalfuncional} with $D_i=0$, $i=0,\ldots,n-1$, has a unique solution for every $\sigma \in L^1(I)$. Then, for every $\sigma\in L^1(I)$ and $c_0,\ldots,c_{n-1}\in\mathbb{R}$, there exists a unique $u\in W^{n,1}(I)$ such that
	\begin{equation}
		\label{problemadeltas}
		K_n^{\mathcal{D}}u+\sum_{k=1}^{l}\gamma_k(t)\mathcal{C}_k(u)=\sigma(t)+\sum_{r=0}^{n-1}c_r\,\delta_a^{(r)}, \quad \text{in }\mathcal{D}'(J_a).
	\end{equation}
\end{lemma}
\begin{proof}
	By \eqref{Kn-general-identity}, $u$ satisfies \eqref{problemadeltas} if and only if $K_nu+\sum_{k=1}^{l}\gamma_k\mathcal{C}_k(u)=\sigma$ a.e. in $I$ and
	\begin{equation*}
		\sum_{j=r+1}^{n}\sum_{i=0}^{j-1-r}\Gamma_{i,j,r}(a)\,u^{(i)}(a)=c_r, \qquad r=0,\ldots,n-1.
	\end{equation*}
	As in the proof of Theorem \ref{equivalenciainicial}, this system is triangular with diagonal coefficients $\Gamma_{n-1-r,n,r}(a)=1$, so it determines $u(a),\ldots,u^{(n-1)}(a)$ in a unique way. Finally, if $p$ is the polynomial of degree $n-1$ with these derivatives at $a$, then $u-p$ must be the solution of Problem \eqref{inicialnolocalfuncional} with $D_i=0$ and $\sigma-K_np-\sum_{k=1}^{l}\gamma_k\mathcal{C}_k(p)$ instead of $\sigma$, which exists and is unique by assumption.
\end{proof}

\begin{remark}\label{eta0general}
	The results of this section remain valid if $u^{(n)}(t)$ is replaced by $u^{(n)}(\eta_0(t))$, where $\eta_0$ is an increasing $C^{n+1}$-diffeomorphism of $I$ onto itself. Indeed, the change of independent variable $\tau=\eta_0(t)$ transforms the equation into one of the same form with $\eta_0=\mathrm{id}$, coefficients $a_k\circ\eta_0^{-1}$, deviating arguments $\eta_k\circ\eta_0^{-1}$, and functions $\gamma_k\circ\eta_0^{-1}$ and $\sigma\circ\eta_0^{-1}$, while the boundary conditions remain unchanged, since they only involve $u$. If the computations in the proof of Theorem \ref{equivalenciainicial} are carried out directly with a general $\eta_0$, one obtains $\Gamma_{i,n,n-1-i}(a)=\bigl(\eta_0'(a)\bigr)^{-(n-i)}\neq0$, so the triangular argument also works in that case.
\end{remark}

As a corollary of the previous theorem, we obtain the following result, which holds for any ordinary differential equation:
\begin{corollary}
	\label{coroordi}
	Consider the problem
	\begin{equation}
		\left\{
		\begin{aligned}
			L_nu(t)
			+
			\sum_{k=1}^{l}
			\gamma_k(t)\mathcal{C}_k(u)
			&=
			\sigma(t),
			&&t\in I,
			\\
			u^{(i)}(a)
			&=
			D_i(u),
			&&i=0,\ldots,n-1,
		\end{aligned}
		\right.
		\label{inicialnolocal}
	\end{equation}
	where
	\begin{equation}
		\begin{aligned}
			L_nu(t)
			:=
			u^{(n)}(t)
			+
			a_1(t)u^{(n-1)}(t)
			+\cdots
			+
			a_{n-1}(t)u'(t)
			+
			a_n(t)u(t),
			\qquad t\in I.
		\end{aligned}
		\label{defl}
	\end{equation}
	Then Problem \eqref{inicialnolocal} is equivalent, in the
	distributional sense, to
	\begin{equation}
		\left\{
		\begin{aligned}
			&L_n^{\mathcal D}u
			+
			\sum_{k=1}^{l}
			\gamma_k(t)\mathcal{C}_k(u)
			=
			\sigma(t)
			\\
			&\quad
			+
			\sum_{j=1}^{n}
			\sum_{i=0}^{j-1}
			\sum_{r=0}^{j-1-i}
			(-1)^{j-1-i-r}
			\binom{j-1-i}{r}
			a_{n-j}^{(j-1-i-r)}(a)
			D_i(u)\delta_a^{(r)},
			&&\text{in }\mathcal{D}'(J_a),
			\\
			&u^{(i)}(a^-)
			=
			0,
			&&i=0,\ldots,n-1,
		\end{aligned}
		\right.
		\label{inicialarriba}
	\end{equation}
	where $L_n^{\mathcal D}u$ denotes the
	distributional realization of $L_nu$.
\end{corollary}

Furthermore, if the functions $a_j(t)$ are constant for $j=1, \ldots, n-1$, then we have
\begin{corollary}
	\label{coroconstante}
		The problem
	\begin{equation}
		\left\{
		\begin{aligned}
			L_n^c u(t)+\sum_{k=1}^{l} \gamma_k(t)\,\mathcal{C}_k(u) &= \sigma(t), \quad && t \in I , \\
			u^{(i)}(a) &= D_i(u), \quad && i = 0, \ldots, n-1,
		\end{aligned}
		\right.
		\label{inicialnolocalcons}
	\end{equation}
	where 
	\begin{equation}
		L_{n}^cu(t)  \equiv u^{(n)}(t)+a_{1}u^{(n-1)}(t)+\cdots+a_{n-1}u'(t)+a_{n}u(t), \, t \in I,
		\label{deflnc}
	\end{equation}
	is equivalent, in the distributional sense, to
	\begin{equation}
		\left\{
		\begin{aligned}
			L_n^{c, \mathcal{D}} u(t)+\sum_{k=1}^{l} \gamma_k(t)\,\mathcal{C}_k(u) &= \sigma(t)+\sum_{j=1}^n\sum_{i=0}^{j-1}  a_{n-j} D_{i}(u)\delta_a^{(j-1-i)}, \quad && \textup{in } \mathcal{D}'(J_a) , \\
			u^{(i)}(a^-) &= 0, \quad && i = 0, \ldots, n-1,
		\end{aligned}
		\right.
		\label{inicialarribacons}
	\end{equation}
	where $L_n^{c,\mathcal D}u$ denotes the
	distributional realization of $L_n^cu$.
\end{corollary}

\subsubsection{Final problem}
All the results established for the initial problem can be extended to the final problem in an analogous manner. For this purpose, we consider the following two problems.

First,
\begin{equation}
	\left\{
	\begin{aligned}
		K_nu(t)
		+
		\sum_{k=1}^{l}
		\gamma_k(t)\mathcal{C}_k(u)
		&=
		\sigma(t),
		&&t\in I,
		\\
		u^{(i)}(b)
		&=
		D_i(u),
		&&i=0,\ldots,n-1.
	\end{aligned}
	\right.
	\label{finalnolocalfuncional}
\end{equation}

Second,
\begin{equation}
	\left\{
	\begin{aligned}
		K_n^{\mathcal D}u
		+
		\sum_{k=1}^{l}
		\gamma_k(t)\mathcal{C}_k(u)
		&=
		\sigma(t)
		-
		\sum_{j=1}^{n}
		\sum_{i=0}^{j-1}
		\sum_{r=0}^{j-1-i}
		\Gamma_{i,j,r}(b)
		D_i(u)\delta_b^{(r)},
		&&\text{in }\mathcal{D}'(J_b),
		\\
		u^{(i)}(b^+)
		&=
		0,
		&&i=0,\ldots,n-1,
	\end{aligned}
	\right.
	\label{finalfuncionalarriba}
\end{equation}
where
\begin{equation*}
J_b=(a,b+\varepsilon),
\qquad
\varepsilon>0.
\end{equation*}

Proceeding as in the case of the initial problem, it is
straightforward to verify the following result.
\begin{theorem}
	\label{equivalenciafinal}
	Assume that
	\begin{equation}
		\eta_i(b)=b, \quad i=1, \ldots, n-1
		\label{compatibility-eta-final}
	\end{equation}
	Then Problems \eqref{finalnolocalfuncional} and
	\eqref{finalfuncionalarriba} are equivalent in the
	distributional sense.
\end{theorem}
\begin{proof}
	It is analogous to the proof of Theorem \ref{equivalenciainicial}, now extending $u$ by zero to the right of $b$. The only difference is that the integration by parts produces boundary terms at $b$ instead of $a$, with the opposite sign, since $\widetilde{u}^{(i)}$ jumps from $u^{(i)}(b)$ to $0$ at $b$. This is the reason for the minus sign in \eqref{finalfuncionalarriba}.
\end{proof}

Moreover, corollaries analogous to Corollaries
\ref{coroordi} and \ref{coroconstante} can be obtained from
Theorem \ref{equivalenciafinal}.

\subsubsection{Periodic problem}

The above results can also be extended to the periodic case. In this setting, the natural framework is the circle obtained by identifying the endpoints $a$ and $b$. 

For this purpose, we consider two problems:

First,
\begin{equation}
	\left\{
	\begin{aligned}
		L_n^c u(t)+\alpha(t)u(\eta(t))+\sum_{k=1}^{l}\gamma_k(t)\mathcal{C}_k(u) &= \sigma(t), \quad && t \in I,  \\
		u^{(i)}(a)-u^{(i)}(b) &= D_i(u), \quad && i = 0, \ldots, n-1,
	\end{aligned}
	\right.
	\label{periodiconolocalfuncional}
\end{equation}
where $L_n^c$ is given by \eqref{deflnc}, $\alpha \in L^1(I)$, $\mathcal{C}_k$ are linear functionals of the form \eqref{formafuncional} and $\gamma_k \in L^1(I)$ for all $k=1, \ldots, l$. Moreover, $\eta:I \rightarrow \overline{I}$ is measurable (no further regularity is needed, since $u(\eta(t))$ is a zero-order term). Finitely many terms $\sum_p \alpha_p(t)u(\eta_p(t))$ can be included in the same way.

Second, let $\mathbb{T}:=\mathbb{R}/(b-a)\mathbb{Z}$ and let $\mathcal{D}(\mathbb{T})$ be the space of $(b-a)$-periodic $C^\infty$ functions. Every $u\in W^{n,1}(I)$ defines, through its $(b-a)$-periodic extension $\overline{u}$, a distribution on $\mathbb{T}$, whose derivatives may have jumps at the point $a\equiv b$. We consider the problem
\begin{equation}
	L_n^{c,\mathcal{D}} u+\alpha(t)u(\eta(t))+\sum_{k=1}^{l}\gamma_k(t)\mathcal{C}_k(u) = \sigma(t)+\sum_{j=1}^n\sum_{i=0}^{j-1} a_{n-j}D_i(u)\delta_a^{(j-1-i)}, \quad \text{in } \mathcal{D}'(\mathbb{T}).
	\label{periodicofuncionalarriba}
\end{equation}

\begin{theorem}
	\label{equivalenciaperiodico}
	A function $u \in W^{n,1}(I)$ is a solution of \eqref{periodiconolocalfuncional} if and only if its periodic extension $\overline{u}$ satisfies \eqref{periodicofuncionalarriba}.
\end{theorem}
\begin{proof}
	Let $\varphi\in \mathcal{D}(\mathbb{T})$ and $j\in\{1,\ldots,n\}$. Since $\varphi$ is $(b-a)$-periodic, integrating by parts $j$ times we obtain
	\begin{equation*}
		\left\langle \overline{u}^{(j)},\varphi\right\rangle=(-1)^j\int_a^b u(t)\varphi^{(j)}(t)\,dt=\int_a^b u^{(j)}(t)\varphi(t)\,dt+\sum_{i=0}^{j-1}\left(u^{(i)}(a)-u^{(i)}(b)\right)\left\langle \delta_a^{(j-1-i)},\varphi\right\rangle.
	\end{equation*}
	The remaining terms of the equation are regular distributions. Hence, $\overline{u}$ satisfies \eqref{periodicofuncionalarriba} if and only if $u$ satisfies the equation in \eqref{periodiconolocalfuncional} for a.e. $t\in I$ and
	\begin{equation*}
		\sum_{j=1}^{n}\sum_{i=0}^{j-1}a_{n-j}\left(u^{(i)}(a)-u^{(i)}(b)-D_i(u)\right)\delta_a^{(j-1-i)}=0.
	\end{equation*}
	Since $a_0=1$, the coefficient of $\delta_a^{(n-1-i)}$ in this sum is $u^{(i)}(a)-u^{(i)}(b)-D_i(u)$ plus a linear combination of the same differences with smaller indices. Thus, as in the proof of Theorem \ref{equivalenciainicial}, the sum vanishes if and only if $u^{(i)}(a)-u^{(i)}(b)=D_i(u)$ for $i=0,\ldots,n-1$.
\end{proof}

\subsection{Explicit expression of the Green's function}
This distributional formulation of the problem allows us to obtain the Green's function for the problem with nonlocal conditions from the Green's function of the initial, the final or the periodic one. To this end, we state the following theorem:

\subsubsection{Initial problem}
We begin with the initial problem. First, we fix the meaning of the derivatives of the Green's function with respect to $s$ at $s=a$ that appear in the formulas below.
%\begin{remark}
%	\label{respuestadelta}
%	Let $G$ be the Green's function of Problem \eqref{inicialnolocalfuncional} with $D_i=0$, $i=0,\ldots,n-1$. For $r=0,\ldots,n-1$, we denote by $(-1)^r\left.\frac{\partial^r}{\partial s^r}G(t,s)\right|_{s=a}$ the unique solution of \eqref{problemadeltas} given by Lemma \ref{unicidad} with $\sigma=0$, $c_r=1$ and $c_i=0$ for $i\neq r$, where, as in Notation \ref{notacionlimites}, the functional terms are evaluated at $a^+$. If the functional part of the equation does not evaluate $u,\ldots,u^{(n-1)}$ at $a$, this function is the usual right derivative of $G$ with respect to $s$ at $s=a$: it is the limit, as $s\to a^+$, of the solutions with right-hand side $\delta_s^{(r)}$, and this limit can be taken in the functional terms since they do not evaluate the solution at $a$. Otherwise this is no longer true, and the function has to be computed from an expression of $G$ in which these evaluations appear explicitly, by differentiating with respect to $s$, taking $s=a$ and only then letting $t\to a^+$, so that $t>s=a$. For instance, for $u'(t)+u(0)=\sigma(t)$, $u(0)=0$, on $[0,1]$, we have $G(t,s)=\chi_{[s,1]}(t)$ for $s>0$, whereas $G(t,0)=1-t$. The same convention is used at $s=b$ for the final problem, with $b^-$ instead of $a^+$, and at $s=a$ for the periodic problem.
%\end{remark}
\begin{remark}
	\label{respuestadelta}
	Let $G$ be the Green's function of Problem \eqref{inicialnolocalfuncional} with $D_i=0$, $i=0,\dots,n-1$. For $r=0,\dots,n-1$, we denote by
	\begin{equation*}
	(-1)^r\,\frac{\partial^r G}{\partial s^r}(t,s)\Big|_{s=a}
	\end{equation*}
	the solution of \eqref{problemadeltas} given by Lemma \ref{unicidad} with $\sigma=0$, $c_r=1$ and $c_i=0$ for $i\neq r$. This function is still obtained from $G$, provided that $s=a$ is regarded as a point to the left of $t$: we differentiate $G(t,s)$ with respect to $s$, set $s=a$, and only then let $t\to a^+$. If the functional part of the equation does not evaluate $u,\dots,u^{(n-1)}$ at $a$, this is just the right derivative of $G$ with respect to $s$ at $s=a$. Otherwise, the order matters, since the evaluations at $a$ vanish for $s>a$ but not for $s=a$. %For instance, for $u'(t)+u(0)=\sigma(t)$, $u(0)=0$, on $[0,1]$, we have $G(t,s)=\chi_{[s,1]}(t)-t\,\chi_{[s,1]}(0)$, so that $G(t,s)=\chi_{[s,1]}(t)$ for $s>0$, whereas $G(t,0)=1-t$. 
	The same convention is used at $s=b$ for the final problem, with $b^-$ instead of $a^+$, and at $s=a$ for the periodic problem.
\end{remark}
\begin{theorem}
	\label{greeninicial}
	Assume that Problem \eqref{inicialnolocalfuncional} with initial homogeneous conditions (that is, $D_i=0$ for all $i=0, \ldots, n-1$) is nonresonant, let $G$ denote its Green's function and let $\sigma \in L^1(I)$. Assume, moreover, that $\eta_j(a)=a$ for $j=1,\ldots,n-1$, and let $\left.\frac{\partial^r}{\partial{s}^r}G(t,s) \right|_{s=a}$, $r=0,\ldots,n-1$, be as in Remark \ref{respuestadelta}. Suppose that
	\begin{equation}
		\det(A+I_n) \neq 0
	\end{equation}
	with $I_n$ the identity matrix of order $n$ and $A=(a_{ij})_{n \times n}$, $i,j \in \{1, \ldots, n\}$ satisfying
	\begin{equation}
		\label{formaa}
		a_{i,j} \equiv -\sum_{m=j}^{n} \sum_{r=0}^{m-j} (-1)^r \, \Gamma_{j-1,m,r}(a)D_{i-1}\left(\left.\frac{\partial^r}{\partial s^r}G(\cdot,s)\right|_{s=a}\right),
	\end{equation}
	where $\Gamma$ is given by \eqref{Gamma}.
	Then, Problem \eqref{inicialnolocalfuncional} has a unique solution $u \in W^{n,1}(I)$ such that
	\begin{equation*}
		u(t)= \int_a^b H(t,s) \sigma(s) \mathrm{d}s,
	\end{equation*}
	where
	\begin{equation}
		\label{formah}
		H(t,s)=G(t,s)+\sum_{j=1}^{n}\sum_{i=0}^{j-1}\sum_{r=0}^{j-1-i}\sum_{k=1}^n (-1)^{r}\, \Gamma_{i,j,r}(a)\left.\frac{\partial^r}{\partial s^r}G(t,s)\right|_{s=a}\tilde{a}_{i+1,k} D_{k-1}\left(G(\cdot,s) \right),
	\end{equation}
	with $\tilde{A}=\left(\tilde{a}_{ij} \right)_{n \times n}$ denoting the inverse of matrix $A+I_n$.
	We say that $H$ is the Green's function related to Problem \eqref{inicialnolocalfuncional}.
\end{theorem}
\begin{proof}
	Let $u$ be a solution of Problem \eqref{inicialnolocalfuncional}. By Theorem \ref{equivalenciainicial}, $\widetilde{u}$ satisfies \eqref{problemadeltas} with
	\begin{equation*}
		c_r=\sum_{j=r+1}^{n}\sum_{i=0}^{j-1-r}\Gamma_{i,j,r}(a)D_i(u), \qquad r=0,\ldots,n-1.
	\end{equation*}
	Since $G$ is the Green's function of Problem \eqref{inicialnolocalfuncional} with $D_i=0$ for all $i=0, \ldots, n-1$, Lemma \ref{unicidad}, the linearity of the problem and Remark \ref{respuestadelta} give
	\begin{equation}
		\label{primera}
		u(t)=\int_a^b G(t,s) \sigma(s) \mathrm{d}s+\sum_{j=1}^{n} \sum_{i=0}^{j-1} \sum_{r=0}^{j-1-i} (-1)^{r}\, \Gamma_{i,j,r}(a) D_i(u) \left.\frac{\partial^r}{\partial s^r}G(t,s)\right|_{s=a}.
	\end{equation}
	Next, we apply the operators $D_m$ on both sides of the equation, obtaining that
	\begin{equation*}
		\begin{aligned}
		D_m(u)&=\int_a^b D_m(G(\cdot,s))\sigma(s) \mathrm{d}s +\sum_{j=1}^{n} \sum_{i=0}^{j-1} \sum_{r=0}^{j-1-i} (-1)^r \, \Gamma_{i,j,r}(a) D_i(u) D_m \left(\left.\frac{\partial^r}{\partial s^r}G(\cdot,s)\right|_{s=a} \right).
		\end{aligned}
	\end{equation*}
	By interchanging the limits in the summation, we obtain that
	\begin{equation*}
		\begin{aligned}
		D_m(u)&=\int_a^b D_m(G(\cdot,s))\sigma(s) \mathrm{d}s +\sum_{i=0}^{n-1} \sum_{j=i+1}^{n} \sum_{r=0}^{j-1-i} (-1)^r \, \Gamma_{i,j,r}(a) D_i(u) D_m \left(\left.\frac{\partial^r}{\partial s^r}G(\cdot,s)\right|_{s=a} \right).
		\end{aligned}
	\end{equation*}
	Therefore, we have that
	\begin{equation}
		\label{sistema}
		\left( A+I_{n} \right)
		\begin{pmatrix}
			D_0(u) \\
			D_1(u) \\
			\vdots \\
			D_{n-1}(u)
		\end{pmatrix}
		=
		\begin{pmatrix}
			\int_{a}^{b}{D_{0}(G(\cdot,s)) \sigma(s) \mathrm{d}s} \\
			\int_{a}^{b}{D_{1}(G(\cdot,s)) \sigma(s) \mathrm{d}s}  \\
			\vdots \\
			\int_{a}^{b}{D_{n-1}(G(\cdot,s)) \sigma(s) \mathrm{d}s} 
		\end{pmatrix},
	\end{equation}
	where $I_n$ is the identity matrix of order $n$ and $A$ is given by equation \eqref{formaa}. From the previous equality, we obtain 
	\begin{equation*}
		D_{r}(u)=\sum_{k=1}^{n} \tilde{a}_{r+1,k}\int_a^b D_{k-1}(G(\cdot,s))\sigma(s) \mathrm{d}s,
	\end{equation*}
	where $\tilde{A}=\left(\tilde{a}_{ij} \right)_{n \times n}$ is the inverse of matrix $A+I_n$.
	Therefore, substituting into expression \eqref{primera}, we arrive at 
	\begin{equation*}
		\begin{aligned}
			u(t)&=\int_a^b G(t,s) \sigma(s) \mathrm{d}s +\sum_{j=1}^{n} \sum_{i=0}^{j-1} \sum_{r=0}^{j-1-i}(-1)^r \, \Gamma_{i,j,r}(a)\left.\frac{\partial^r}{\partial s^r}G(t,s)\right|_{s=a}\sum_{k=1}^{n}\tilde{a}_{i+1,k} \int_a^b D_{k-1}(G(\cdot,s))\sigma(s) \mathrm{d}s.
		\end{aligned}
	\end{equation*}
	Finally, we conclude that
	\begin{equation*}
		u(t)=\int_a^b H(t,s) \sigma(s) \mathrm{d}s,
	\end{equation*}
	where $H$ is given by \eqref{formah}. Conversely, these steps can be reversed: if $D_0(u),\ldots,D_{n-1}(u)$ are replaced in \eqref{primera} by the solution of \eqref{sistema}, the resulting function $u$ satisfies $u^{(i)}(a)=D_i(u)$, $i=0,\ldots,n-1$, so it is a solution of Problem \eqref{inicialnolocalfuncional}. Therefore, $H$ is the Green's function of Problem \eqref{inicialnolocalfuncional}.
\end{proof}

We can deduce a series of corollaries from the previous result. If we consider ordinary differential equations, that is, $\eta_j(t)=t$ for all $j=0, \ldots, n$, then we have
\begin{corollary}
	\label{corogordi}
	Let $G$ be the Green's function of Problem \eqref{inicialnolocal} with $D_i=0$, $i=0, \ldots, n-1$ and let $\sigma \in L^1(I)$. Suppose that
	\begin{equation}
		\det(A+I_n) \neq 0
	\end{equation}
	with $I_n$ the identity matrix of order $n$ and $A=(a_{ij})_{n \times n}$ given by
	\begin{equation}
		a_{i,j} \equiv -\sum_{m=j}^{n} \sum_{r=0}^{m-j} \binom{m-j}{r} \left(a_{n-m}^{(m-j-r)}(a) \right)(-1)^{m-j}D_{i-1}\left(\left.\frac{\partial^r}{\partial s^r}G(\cdot,s)\right|_{s=a}\right), \quad i, j \in \{1, \ldots, n\}.
	\end{equation}
	Then, Problem \eqref{inicialnolocal}  has a unique solution $u \in W^{n,1}(I)$ given by
	\begin{equation*}
		u(t)= \int_a^b H(t,s) \sigma(s) \mathrm{d}s,
	\end{equation*}
	where
	\begin{equation*}
		\begin{aligned}
		&H(t,s)=G(t,s) \\
		&\quad+\sum_{j=1}^{n}\sum_{i=0}^{j-1}\sum_{r=0}^{j-1-i}\sum_{k=1}^n \binom{j-1-i}{r}(-1)^{j-1-i}\left.\frac{\partial^r}{\partial s^r}G(t,s)\right|_{s=a}\left(a_{n-j}^{(j-1-i-r)}(a) \right)
		\tilde{a}_{i+1,k} D_{k-1}\left(G(\cdot,s) \right),
		\end{aligned}
	\end{equation*}
	with $\tilde{A}=\left(\tilde{a}_{ij} \right)_{n \times n}$ denoting the inverse of matrix $A+I_n$.
	We say that $H$ is the Green's function related to Problem \eqref{inicialnolocal}.
\end{corollary}

A particularly interesting case arises when the $a_j$ are constant for all $j=1, \ldots, n-1$, yielding the following result.
\begin{corollary}
	\label{corogconstante}
	Let $G$ be the Green's function of Problem \eqref{inicialnolocalcons} with $D_i=0$, $i=0, \ldots, n-1$ and let $\sigma \in L^1(I)$. If
	\begin{equation}
		\det(A+I_n) \neq 0
	\end{equation}
	with $I_n$ the identity matrix of order $n$ and $A=(a_{ij})_{n \times n}$ given by
	\begin{equation}
		a_{i,j}\equiv
		-\sum_{m=j}^{n} a_{n-m}(-1)^{m-j}
		D_{i-1}\!\left(
		\left. \frac{\partial^{(m-j)}}{\partial s^{(m-j)}}G(\cdot,s)
		\right|_{s=a}
		\right), \quad i, j \in \{1, \ldots, n\},
	\end{equation}
	then, Problem \eqref{inicialnolocalcons} has a unique solution $u \in W^{n,1}(I)$ given by
	\begin{equation*}
		u(t)= \int_a^b H(t,s) \sigma(s) \mathrm{d}s,
	\end{equation*}
	where
	\begin{equation*}
		H(t,s)=G(t,s)+\sum_{j=1}^{n}\sum_{i=0}^{j-1}\sum_{k=1}^n (-1)^{j-1-i}a_{n-j}\tilde{a}_{i+1,k}
		D_{k-1}\!\bigl(G(\cdot,s)\bigr)
		\left.
		\frac{\partial^{(j-1-i)}}{\partial s^{(j-1-i)}}G(t,s)
		\right|_{s=a},
	\end{equation*}
	with $\tilde{A}=\left(\tilde{a}_{ij} \right)_{n \times n}$ denoting the inverse of matrix $A+I_n$.
	We say that $H$ is the Green's function related to Problem \eqref{inicialnolocalcons}.
\end{corollary}

\subsubsection{Final problem}
%Arguing as in the previous cases, we obtain the following theorem regarding the final problem.
Arguing as in Theorem~\ref{greeninicial}, now with
Theorem~\ref{equivalenciafinal} and the versions at $b$ of
Lemma~\ref{unicidad} and Remark~\ref{respuestadelta}, we obtain the
following result.
\begin{theorem}
	\label{greenfinal}
		Assume that Problem \eqref{finalnolocalfuncional} with $D_i=0$, $i=0, \ldots, n-1$, is nonresonant, let $G$ denote its Green's function and let $\sigma \in L^1(I)$. Assume that
	\begin{equation*}
		\det(A+I_n) \neq 0
	\end{equation*}
	with $I_n$ the identity matrix of order $n$ and $A=(a_{ij})_{n \times n}$, $i, j \in \{1, \ldots, n\}$ given by
	\begin{equation*}
		a_{i,j} \equiv \sum_{m=j}^{n} \sum_{r=0}^{m-j} (-1)^r \, \Gamma_{j-1,m,r}(b)D_{i-1}\left(\left.\frac{\partial^r}{\partial s^r}G(\cdot,s)\right|_{s=b} \right).
	\end{equation*}
	Then, Problem \eqref{finalnolocalfuncional} has a unique solution $u \in W^{n,1}(I)$ given by
	\begin{equation*}
		u(t)= \int_a^b H(t,s) \sigma(s) \mathrm{d}s,
	\end{equation*}
	where
	\begin{equation*}
		H(t,s)=G(t,s)-\sum_{j=1}^{n}\sum_{i=0}^{j-1}\sum_{r=0}^{j-1-i}\sum_{k=1}^n (-1)^{r} \, \Gamma_{i,j,r}(b)\left.\frac{\partial^r}{\partial s^r}G(t,s)\right|_{s=b} \tilde{a}_{i+1,k} D_{k-1}\left(G(\cdot,s) \right),
	\end{equation*}
	with $\tilde{A}=\left(\tilde{a}_{ij} \right)_{n \times n}$ denoting the inverse of matrix $A+I_n$.
	We say that $H$ is the Green's function related to Problem \eqref{finalnolocalfuncional}.
\end{theorem}
%\begin{proof}
%	It is analogous to the proof of Theorem \ref{greeninicial}, using Theorem \ref{equivalenciafinal} instead of Theorem \ref{equivalenciainicial}, the analogous version of Lemma \ref{unicidad} at $b$ and the convention of Remark \ref{respuestadelta} at $s=b$. The changes of sign come from the minus sign in \eqref{finalfuncionalarriba}.
%\end{proof}

Moreover, one can also obtain results analogous to those of Corollaries \ref{corogordi} and \ref{corogconstante} for Theorem \ref{greenfinal}.

The results obtained above enable us to write the solution of any problem of the form \eqref{proprin1} with arbitrary nonlocal boundary conditions, in terms of the Green's function of the corresponding initial or final problem. 
To this end, we only need to rewrite Problem \eqref{proprin1} as
\begin{equation*}
	\left\{
	\begin{aligned}
		K_n u(t)+\sum_{k=1}^{l}\gamma_k(t)C_k(u) &= \sigma(t), \quad && t \in I,  \\
		u^{(i)}(a) &= u^{(i)}(a)+\mathcal{N}_{i}(u)-V_{i+1}(u), \quad && i = 0, \ldots, n-1,
	\end{aligned}
	\right.
\end{equation*}
for the initial case or, as
\begin{equation*}
	\left\{
	\begin{aligned}
		K_n u(t)+\sum_{k=1}^{l}\gamma_k(t)C_k(u) &= \sigma(t), \quad && t \in I,  \\
		u^{(i)}(b) &= u^{(i)}(b)+\mathcal{N}_{i}(u)-V_{i+1}(u), \quad && i = 0, \ldots, n-1,
	\end{aligned}
	\right.
\end{equation*}
for the final case. Next, it suffices to apply Theorem \ref{equivalenciainicial} or \ref{equivalenciafinal} with $D_i(u)=u^{(i)}(a)+\mathcal{N}_{i}(u)-V_{i+1}(u)$ or $D_i(u)=u^{(i)}(b)+\mathcal{N}_{i}(u)-V_{i+1}(u)$, respectively, for $i=0, \ldots, n-1$. Of course, one may also take $D_i(u)=u^{(i)}(a)+V_{i+1}(u)-\mathcal{N}_{i}(u)$ (respectively, with $b$ instead of $a$). Both choices give the same Green's function, and in each example we use the most convenient one.

In subsequent sections, we shall illustrate their usefulness through several examples.

\subsubsection{Periodic problem}
Finally, we also study the periodic case. In this setting, arguing as in Theorem~\ref{greeninicial}, now with
Theorem~\ref{equivalenciaperiodico} and the Green's function of the periodic problem in place of that of the initial one, we obtain the following theorem.
\begin{theorem}
	\label{greenperiodico}
		Assume that Problem \eqref{periodiconolocalfuncional} with $D_i=0$, $i=0, \ldots, n-1$, is nonresonant, let $G$ denote its Green's function and let $\sigma \in L^1(I)$. If
	\begin{equation}
		\det(A+I_n) \neq 0
	\end{equation}
	with $I_n$ the identity matrix of order $n$ and $A=(a_{ij})_{n \times n}$ given by
	\begin{equation}
		a_{i,j} \equiv -\sum_{m=j}^{n} a_{n-m} (-1)^{m-j}D_{i-1}\left(\left.\frac{\partial^{(m-j)}}{\partial s^{(m-j)}}G(\cdot,s)\right|_{s=a} \right), \quad i, j \in \{1, \ldots, n\},
	\end{equation}
	then, Problem \eqref{periodiconolocalfuncional} has a unique solution $u \in W^{n,1}(I)$ given by
	\begin{equation*}
		u(t)= \int_a^b H(t,s) \sigma(s) \mathrm{d}s,
	\end{equation*}
	where
	\begin{equation*}
		H(t,s)=G(t,s)+\sum_{j=1}^{n}\sum_{i=0}^{j-1}\sum_{k=1}^n (-1)^{j-1-i}a_{n-j}\tilde{a}_{i+1,k} D_{k-1}\left(G(\cdot,s) \right)\left.\frac{\partial^{(j-1-i)}}{\partial s^{(j-1-i)}}G(t,s)\right|_{s=a}, 
	\end{equation*}
	with $\tilde{A}=\left(\tilde{a}_{ij} \right)_{n \times n}$ denoting the inverse of matrix $A+I_n$.
	We say that $H$ is the Green's function related to Problem \eqref{periodiconolocalfuncional}.
\end{theorem}
%\begin{proof}
%	It is analogous to the proof of Theorem \ref{greeninicial}, using Theorem \ref{equivalenciaperiodico} instead of Theorem \ref{equivalenciainicial}, the Green's function of the periodic problem instead of that of the initial one, and the convention of Remark \ref{respuestadelta} at $s=a$.
%\end{proof}
\begin{remark}
	In a similar way to the previous analysis, and under suitable assumptions, one could deduce the Green's function for a problem with nonlocal conditions \eqref{proprin1} from the Green's function related to other types of boundary conditions, not necessarily initial, periodic, or final conditions. For instance, in the second-order case, one may work with Dirichlet, Neumann, or mixed boundary conditions.
\end{remark}

\subsection{Implicit expression of the Green's function}
\label{implicito}
In addition to obtaining an explicit expression for the Green's function of the nonlocal problem from the corresponding initial, final, or periodic problem, it is also possible to establish an implicit relationship between the two Green's functions, following a line of research similar to that in \cite{cabada2024explicit}. This alternative formulation may be more convenient for certain purposes, particularly when characterizing the regions where the Green's function has a constant sign, as in \cite{MR4895303}.

We present the procedure for the case of the Green's function associated with the initial problem. Nevertheless, the arguments for the final and periodic cases are entirely analogous.

Let $G(t,s)$ denote the Green's function and $u_0$ the solution of
\begin{equation*}
	\left\{
	\begin{aligned}
		K_n u_0(t)+\sum_{k=1}^{l}\gamma_k(t)C_k(u_0)&=\sigma(t) \, &&t \in I, \\
		u_0^{(i)}(a) &= 0, \quad && i = 0, \ldots, n-1.
	\end{aligned}
	\right.
\end{equation*}
Similarly, let $H(t,s)$ denote the Green's function and $u_1$ the solution of 
\begin{equation}
	\left\{
	\begin{aligned}
		K_n^{\mathcal{D}} u_1(t)+\sum_{k=1}^{l}\gamma_k(t)C_k(u_1)-\sum_{j=1}^{n} \sum_{i=0}^{j-1} \sum_{r=0}^{j-1-i} \Gamma_{i,j,r}(a) D_i(u_1)\delta_a^{(r)}(t)&=\sigma(t), \, && \textup{ in } \mathcal{D}'(J_a), \\
		u_1^{(i)}(a^-) &= 0, \quad && i = 0, \ldots, n-1.
	\end{aligned}
	\right.
\end{equation}
Combining the two previous expressions, we obtain the following identity.
\begin{equation*}
	\begin{aligned}
	K_n^{\mathcal{D}} u_0(t)+\sum_{k=1}^{l}\gamma_k(t)C_k(u_0)&-\sum_{j=1}^{n} \sum_{i=0}^{j-1} \sum_{r=0}^{j-1-i} \Gamma_{i,j,r}(a) D_i(u_0)\delta_a^{(r)}(t)=\sigma(t) \\
	&-\sum_{j=1}^{n} \sum_{i=0}^{j-1} \sum_{r=0}^{j-1-i} \Gamma_{i,j,r}(a) D_i(u_0)\delta_a^{(r)}(t).
	\end{aligned}
\end{equation*}
Hence, using the convention of Remark \ref{respuestadelta} for $H$,
\begin{equation*}
	\begin{aligned}
	u_0(t)&=\int_a^b H(t,s) \sigma(s) \mathrm{d}s-\int_a^b H(t,s)\sum_{j=1}^{n} \sum_{i=0}^{j-1} \sum_{r=0}^{j-1-i} \Gamma_{i,j,r}(a) D_i(u_0)\delta_a^{(r)}(s) \\
	&=\int_a^b H(t,s) \sigma(s) \mathrm{d}s- \sum_{j=1}^{n} \sum_{i=0}^{j-1} \sum_{r=0}^{j-1-i} (-1)^r \left.\frac{\partial^r}{\partial s^r}H(t,s)\right|_{s=a}\,\Gamma_{i,j,r}(a) D_i(u_0) \\
	&=\int_a^b H(t,s) \sigma(s) \mathrm{d}s- \sum_{j=1}^{n} \sum_{i=0}^{j-1} \sum_{r=0}^{j-1-i} (-1)^r \left.\frac{\partial^r}{\partial s^r}H(t,s)\right|_{s=a}\,\Gamma_{i,j,r}(a) D_i\left(\int_a^b G(\cdot,s) \sigma(s) \mathrm{d}s\right).
	\end{aligned}
\end{equation*}
We finally obtain that
\begin{equation}
	G(t,s)=H(t,s)-\sum_{j=1}^{n} \sum_{i=0}^{j-1} \sum_{r=0}^{j-1-i} (-1)^r \left.\frac{\partial^r}{\partial s^r}H(t,s)\right|_{s=a}\,\Gamma_{i,j,r}(a)D_i \left(G(\cdot,s) \right).
\end{equation}
Following a similar argument, it can also be shown that
\begin{equation}
	H(t,s)=G(t,s)+\sum_{j=1}^{n} \sum_{i=0}^{j-1} \sum_{r=0}^{j-1-i} (-1)^r \left.\frac{\partial^r}{\partial s^r}G(t,s)\right|_{s=a}\,\Gamma_{i,j,r}(a)D_i \left(H(\cdot,s) \right).
\end{equation}

This expression establishes an implicit connection between the Green's function associated with the initial value problem and the Green's function corresponding to the same differential equation subject to other, not necessarily local, boundary conditions. Such a relationship can be useful, for instance, in deriving qualitative properties of the Green's functions, including monotonicity as well as growth and decay behavior.

\subsection{Examples}
To illustrate the applicability of the results developed in this section, we consider a couple of examples.
\begin{example}
First, we consider the following problem, which was already analyzed in \cite{cabada2021green}:
\begin{equation}
	\left\{
	\begin{aligned}
		u'(t)+Mu(t) &= \sigma(t), \quad && t \in J:=[0, 1], \\
		u(0)-u(1) &= m \int_0^1 u(s) \mathrm{d}s.
	\end{aligned}
	\right.
	\label{ejemplomouhcine}
\end{equation}
It is easy to see that this problem is a particular case of Problem \eqref{inicialnolocalcons} by considering $L_n^c u(t)=u'(t)+Mu(t)$ and $D_0(u)=u(1)+m \int_0^1 u(s) \mathrm{d}s$.

Therefore, following Corollary \ref{coroconstante}, we obtain that it is equivalent in the distributional sense to:
\begin{equation*}
	\left\{
	\begin{aligned}
		u'(t)+Mu(t) &= \sigma(t)+\delta(t)(u(1)+m\int_{0}^1{u(s) \mathrm{d}s}), && \textup{ in } \mathcal{D}'((-\varepsilon,1)), \\
		u(0^-)&= 0.
	\end{aligned}
	\right.
\end{equation*}
Hence, provided that $m \neq M$, Corollary \ref{corogconstante} guarantees that its Green's function, which we denote by $H$, is given by
\begin{equation*}
	H(t,s)=G_I(t,s)+G_I(t,0) \frac{G_I(1,s)+m\int_0^1{G_I(r,s) \mathrm{d}r}}{1- \left( G_I(1,0)+m \int_0^1{G_I(r,0) \mathrm{d}r}\right)},
\end{equation*}
where $G_I$ is the Green's function of the corresponding initial value problem.

On the other hand, Theorem \ref{equivalenciafinal} implies that Problem \eqref{ejemplomouhcine} is distributionally equivalent to
\begin{equation*}
	\left\{
	\begin{aligned}
		u'(t)+Mu(t) &= \sigma(t)-\delta_1(t)(u(0)-m\int_{0}^1{u(s) \mathrm{d}s}), && \textup{in } \mathcal{D}'((0, 1+\varepsilon)), \\
		u(1^+)&= 0.
	\end{aligned}
	\right.
\end{equation*}
Thus, following Theorem \ref{greenfinal}, we have that, whenever $m \neq M$,
\begin{equation*}
	H(t,s)=G_F(t,s)-G_F(t,1) \frac{G_F(0,s)-m\int_0^1{G_F(r,s) \mathrm{d}r}}{1+ \left( G_F(0,1)-m \int_0^1{G_F(r,1) \mathrm{d}r}\right)},
\end{equation*}
where $G_F$ is the Green's function of the final problem.

Finally, by Theorem \ref{equivalenciaperiodico}, Problem \eqref{ejemplomouhcine} is distributionally equivalent to
\begin{equation*}
	u'(t)+Mu(t) = \sigma(t)+\delta_0(t)\,m\int_{0}^1{u(s) \mathrm{d}s}, \quad \textup{in } \mathcal{D}'(\mathbb{T}),
\end{equation*}
where now $\mathbb{T}=\mathbb{R}/\mathbb{Z}$, that is, $0$ and $1$ are identified.
From this we deduce that, whenever $m \neq M$ and $M \neq 0$,
\begin{equation*}
	H(t,s)=G_P(t,s)+G_P(t,0) \frac{m\int_0^1{G_P(r,s) \mathrm{d}r}}{1- m \int_0^1{G_P(r,0) \mathrm{d}r}},
\end{equation*}
where $G_P$ is the Green's function of the periodic problem.

By carrying out the computations using any of the three formulations above, we obtain that
\begin{equation*}
H(t,s)=\frac{m}{M-m}\frac{e^{-Mt}}{1-e^{-M}}+
\frac{1}{1-e^{-M}}
\begin{cases}
	e^{-M(t-s)}, & 0 \leq s \leq t \leq 1, \\[6pt]
	e^{-M(t-s+1)}, & 0 < t < s \leq 1,
\end{cases}
\end{equation*}
which coincides with \cite[Equation $(24)$]{cabada2021green}. For $M=0$, $H$ is obtained by continuity.

Therefore, we see that our method allows us to obtain the Green's function for problems with nonlocal boundary conditions.
\end{example}

\begin{example}
	\label{ex216}
Moreover, the results presented above are more general than those obtained in \cite{cabada2021green}, as they also allow us to deal with a wide class of functional equations.

As an example of this part, we consider the problem:
\begin{equation}
	\begin{aligned}
		u'(t)+mu(-t)+Mu([t]) = \sigma(t), \quad  t \in  [-1, 1], \quad u(-1)=u(1). 
	\end{aligned}
	\label{ejemplopaula}
\end{equation}
Here, as in \cite{cabada2025reflection}, $[t]$ denotes the symmetric integer part, that is, $[t]=n$ if $t\in[n,n+1)$ and $[t]=-n$ if $t\in(-n-1,-n]$, for $n\in\{0,1,2,\ldots\}$. In particular, $[t]=0$ for all $t\in(-1,1)$, so the term $Mu([t])$ does not evaluate $u$ at the endpoints, except on a set of measure zero.
In \cite{cabada2025reflection}, the Green's function of the previous problem was obtained and the region where it has constant sign was determined. Following the results presented in this section, we can obtain the Green's function for other boundary conditions as well as for nonlocal problems. For instance, taking into account that, by Theorem \ref{equivalenciaperiodico} (with $D_0(u)=-u(1)$), the initial value problem is equivalent to
\begin{equation*}
u'(t)+mu(-t)+Mu([t])=\sigma(t)-\delta_{-1}(t)u(1), \quad \textup{in }  \mathcal{D}'(\mathbb{T}),
\end{equation*}
 we have that
\begin{equation*}
	G_I(t,s)=G_P(t,s)-G_P(t,-1^+) \frac{G_P(1,s)}{1+G_P(1,-1^+)},
\end{equation*}
provided that $1+G_P(1,-1^+)\neq 0$, where $G_I$ is the Green's function of the initial problem and $G_P$ is the Green's function of the periodic problem, obtained in \cite{cabada2025reflection}. We thus present a simple relation between the Green's function of the initial problem and the Green's function of the periodic one.

Therefore, knowing the Green's function of the periodic problem allows us to deduce the Green's function for the same operator under different boundary conditions. Furthermore, in some cases, knowledge of the constant sign region for the periodic Green's function also helps determine the corresponding regions for other boundary conditions.
\end{example}

\section{Fundamental solutions of functional differential problems}
\label{fundamental}
In this section, we compute the fundamental solutions of the equation. Every solution of the homogeneous equation is a linear combination of them, and they are the usual tool to construct the Green's function of a boundary value problem. We show that they can be written in terms of the derivatives of the Green's function of the reference problem with respect to its second variable.
%Once the theoretical framework has been established, this section is devoted to computing the expressions of the fundamental solutions, which play a crucial role in describing the general solution of the problem. Indeed, they constitute the basic building blocks of the solution space and encode the essential properties of the underlying differential operator. Their explicit determination will allow us not only to characterize all solutions of the associated homogeneous problem but also to derive integral representations and Green's functions for related boundary value problems. 

For this purpose, we introduce them as follows. We assume that the corresponding homogeneous initial, final and periodic problems are nonresonant.

Let $w_I^{q}(t)$, $q=0, \ldots, n-1$ be the unique solution of problem
\begin{equation}
	\begin{aligned}
	\label{inicialfundamental}
	K_n u(t)+\sum_{k=1}^{l}\gamma_k(t)C_k(u)&=0, \, && \textup{a.e. } t\in I, \\
	 u^{(q)}(a)=1, \, u^{(i)}(a)&=0, \, && i=0, \ldots, n-1, \, i\neq q,
	\end{aligned}
\end{equation}
$w_F^q(t)$, $q=0, \ldots, n-1$ the unique solution of
\begin{equation}
	\begin{aligned}
	\label{finalfundamental}
	K_n u(t)+\sum_{k=1}^{l}\gamma_k(t)C_k(u)&=0, \, &&\textup{a.e. } t \in I, \\
	 u^{(q)}(b)=1, \, u^{(i)}(b)&=0, \, && i=0, \ldots, n-1, \, i \neq q,
	\end{aligned}
\end{equation}
and $w_P^q(t)$, $q=0, \ldots, n-1$ the unique solution of
\begin{equation}
	\begin{aligned}
	L_n^c u(t)+\alpha(t)u(\eta(t))+\sum_{k=1}^{l}\gamma_k(t)C_k(u)&=0, \, && \textup{a.e. }t \in I,\\
	 u^{(q)}(a)-u^{(q)}(b)=1, \, u^{(i)}(a)-u^{(i)}(b)&=0,\, && i=0, \ldots, n-1, \, i \neq q.
	 \label{periodicofundamental}
	\end{aligned}
\end{equation}
Following Theorem \ref{equivalenciainicial}, we have that Problem \eqref{inicialfundamental} is equivalent to:
\begin{equation*}
	\begin{aligned}
	K_n^{\mathcal{D}} u(t)+\sum_{k=1}^{l}\gamma_k(t)C_k(u)&=
	 \sum_{j=q+1}^{n} \sum_{r=0}^{j-1-q} \Gamma_{q,j,r}(a) \delta_a^{(r)}(t), \,  && \textup{ in } \mathcal{D}'(J_a), \\
	 u^{(i)}(a^-)&=0, && i=0, \ldots, n-1,
	\end{aligned}
\end{equation*}
for each $q=0, \ldots, n-1$. Next, by Lemma \ref{unicidad} and Remark \ref{respuestadelta}, we see that
\begin{equation*}
	w_I^q(t)=\sum_{j=q+1}^{n} \sum_{r=0}^{j-1-q} (-1)^{r} \, \Gamma_{q,j,r}(a) \left.\frac{\partial^r}{\partial s^r}G_I(t,s)\right|_{s=a}, \quad q=0, \ldots, n-1,
\end{equation*}
where $G_I(t,s)$ is the Green's function of the initial problem.

In a similar way, and now following Theorems \ref{equivalenciafinal} and \ref{greenfinal}, we have that Problem \eqref{finalfundamental} is equivalent to:
\begin{equation*}
	\begin{aligned}
	K_n^{\mathcal{D}} u(t)+\sum_{k=1}^{l}\gamma_k(t)C_k(u)&= -\sum_{j=q+1}^{n}  \sum_{r=0}^{j-1-q} \Gamma_{q,j,r}(b) \delta_b^{(r)}(t), \,  && \textup{in } \mathcal{D}'(J_b), \\
	u^{(i)}(b^+)&=0, && i=0, \ldots, n-1,
	\end{aligned}
\end{equation*}
for each $q=0, \ldots, n-1$. And, therefore
\begin{equation*}
	w_F^q(t)=-\sum_{j=q+1}^{n} \sum_{r=0}^{j-1-q} (-1)^{r} \, \Gamma_{q,j,r}(b) \left.\frac{\partial^r}{\partial s^r}G_F(t,s)\right|_{s=b}, \quad q=0, \ldots, n-1,
\end{equation*}
where $G_F(t,s)$ is the Green's function of the final problem.

Finally, following Theorems \ref{equivalenciaperiodico} and \ref{greenperiodico}, we have that Problem \eqref{periodicofundamental} is equivalent to
\begin{equation*}
	L_n^{c,\mathcal{D}} u+\alpha(t)u(\eta(t))+\sum_{k=1}^{l}\gamma_k(t)C_k(u)= \sum_{j=q+1}^n  a_{n-j} \delta_a^{(j-1-q)}, \quad \textup{in } \mathcal{D}'(\mathbb{T}),
\end{equation*}
for each $q=0, \ldots, n-1$. And, therefore
\begin{equation*}
	w_P^q(t)=\sum_{j=q+1}^n  a_{n-j} (-1)^{j-1-q}\left.\frac{\partial^{(j-1-q)}}{\partial s^{(j-1-q)}}G_P(t,s)\right|_{s=a}, \quad q=0, \ldots, n-1,
\end{equation*}
where $G_P(t,s)$ is the Green's function of the periodic problem.

\begin{example}
	\label{fundamentalhill}
	As a representative example, we consider Hill's equation, that is:
	\begin{equation*}
		u''(t)+p(t)u(t)=0, \quad t \in [a,b].
	\end{equation*}
	From the previous results, it is straightforward to see that
		\begin{equation*}
		\begin{aligned}
			w_I^0(t) &= -\left.\frac{\partial}{\partial s}G_I(t,s)\right|_{s=a}, 
			& \quad w_F^0(t) &= \left.\frac{\partial}{\partial s}G_F(t,s)\right|_{s=b}, 
			& \quad w_P^0(t) &= -\left.\frac{\partial}{\partial s}G_P(t,s)\right|_{s=a}, \\
			w_I^1(t) &= G_I(t,a), 
			& \quad w_F^1(t) &= -G_F(t,b), 
			& \quad w_P^1(t) &= G_P(t,a).
		\end{aligned}
	\end{equation*}
	We recover the same expressions as in \cite[Section 3]{MR4654441} by a more direct argument.
\end{example}

\section{Differential equations with interior conditions}
\label{interior}
The results obtained above further allow us to derive, as a particular case, the Green's function for a problem with interior conditions from that of the initial one. 
\begin{remark}
	For simplicity, we will henceforth formulate the results in terms of the initial problem. Nevertheless, analogous results can be obtained for the final value problem and, in some cases, for the periodic problem or even for other types of boundary conditions.
\end{remark}
To this end, we consider a problem of the form:
\begin{equation}
	\left\{
	\begin{aligned}
		K_n u(t) +\sum_{k=1}^{l} \gamma_k(t)\mathcal{C}_k(u) &= \sigma(t), \quad && t \in I, \\
		B_{i+1}(u) &= \mathcal{N}_i(u), \quad && i = 0, \ldots, n-1,
	\end{aligned}
	\right.
	\label{prointerior}
\end{equation}
where $K_n$ is given by \eqref{defk}, $\mathcal{C}_k$ and $\mathcal{N}_i: W^{n,1}(I) \rightarrow \mathbb{R}$ are linear continuous operators, $\gamma_k \in L^1(I)$ for all $k=1, \ldots, l$ and $i=0, \ldots, n-1$, and
\begin{equation*}
B_i(u)=\sum_{j=0}^{n-1} \sum_{r=1}^{L} \alpha_j^{i,r} u^{(j)}(c_r), \quad i=1, \ldots, n,
\end{equation*}
with $a \leq c_1 <\ldots<c_L \leq b$.
Following the same reasoning as in the previous section, we can rewrite this problem as:
\begin{equation*}
	\left\{
	\begin{aligned}
		K_n u(t)+\sum_{k=1}^{l} \gamma_k(t)\mathcal{C}_k(u) &= \sigma(t), \quad && t \in I, \\
		u^{(i)}(a)&=u^{(i)}(a)+B_{i+1}(u)-\mathcal{N}_{i}(u), \quad && i = 0, \ldots, n-1.
	\end{aligned}
	\right.
\end{equation*}
By taking $D_i(u)=u^{(i)}(a)+B_{i+1}(u)-\mathcal{N}_{i}(u)$, we can apply Theorems \ref{equivalenciainicial} and \ref{greeninicial} in order to obtain the Green's function of the problem with interior conditions.

\begin{example}
As an example we consider the following problem:
\begin{equation}
	\left\{
	\begin{aligned}
		u'(t)+p(t)u(t) &= \sigma(t), \quad && t \in J, \\
		\sum_{i=0}^{L} \lambda_i u(c_i) &= 0,
	\end{aligned}
	\right.
	\label{ejemplorosana}
\end{equation}
where $L \geq 1$, $\lambda_0, \lambda_1, \ldots, \lambda_L \in \mathbb{R}$, $p:J \rightarrow \mathbb{R}$ and $0 \leq c_0<c_1< \ldots <c_L \leq 1$.
By Corollary \ref{coroordi}, the above problem is equivalent to:
\begin{equation*}
	\left\{
	\begin{aligned}
		u'(t)+p(t)u(t) &= \sigma(t)+\delta(t) \left(u(0)+\sum_{i=0}^L \lambda_i u(c_i) \right), \quad && \textup{in }\mathcal{D}'((-\varepsilon,1)), \\
		u(0^-) &= 0.
	\end{aligned}
	\right.
\end{equation*}
It is not difficult to see that the Green's function of the initial problem, denoted by $G_I$, is given by:
\begin{equation*}
	G_I(t,s)=
	\begin{cases}
		e^{-\int_s^t p(x)\,dx} & \text{if } 0 \le s \le t, \\
		0 & \text{if } t < s \le 1.
	\end{cases}
\end{equation*}
So, following Theorem \ref{greeninicial}, the Green's function $H$ of Problem \eqref{ejemplorosana} is:
\begin{equation*}
	\begin{aligned}
	H(t,s)&=G_I(t,s)+G_I(t,0) \frac{G_I(0,s)+\sum_{i=0}^L \lambda_i G_I(c_i,s)}{1- \left(G_I(0^+,0)+\sum_{i=0}^{L} \lambda_i G_I(c_i,0) \right)} =
	\begin{cases}
		e^{-\int_s^t p(x)\,dx} & \text{if } s \le t \\
		0 & \text{if } s>t
	\end{cases} \\
	& \quad +
	e^{-\int_0^t p(x)\,dx}
	\,
	\frac{
		\begin{cases}
			e^{-\int_s^0 p(x)\,dx} & \text{if } s=0 \\
			0 & \text{if } s>0
		\end{cases}
		+
		\sum_{i=0}^L \lambda_i
		\begin{cases}
			e^{-\int_s^{c_i} p(x)\,dx} & \text{if } s \le c_i \\
			0 & \text{if } s>c_i
		\end{cases}
	}{
		1-\left(
		1+\sum_{i=0}^L \lambda_i e^{-\int_0^{c_i} p(x)\,dx}
		\right)
	}.
	\end{aligned}
\end{equation*}
Simplifying, we obtain that:
\begin{equation*}
	H(t,s)=
	e^{-\int_0^t p(x)\,dx}
	\begin{cases}
		-\Lambda^{-1}\displaystyle\sum_{i=j+1}^{L}\lambda_i e^{-\int_s^{c_i} p(x)\,dx}
		+ e^{\int_0^s p(x)\,dx}
		& \text{if } s\in(c_j,c_{j+1}],\; s\le t, \\[1em]
		-\Lambda^{-1}\displaystyle\sum_{i=j+1}^{L}\lambda_i e^{-\int_s^{c_i} p(x)\,dx}
		& \text{if } s\in(c_j,c_{j+1}],\; s> t,
	\end{cases}
\end{equation*}
for $j=-1,0, \ldots, L$, where $c_{-1}:=0$, $c_{L+1}:=1$ and
\begin{equation*}
	\Lambda=\sum_{i=0}^L \lambda_i e^{-\int_0^{c_i}p(x) \mathrm{d}x} \neq 0.
\end{equation*}
We see that we recover the same expression as in \cite[Equation $(3)$]{MR2869800}, but in an alternative and more direct way.
\end{example}

Therefore, problems with interior conditions can be treated as a particular case of the previous results.

\section{Characterization of the spectra of functional differential equations coupled to different boundary value conditions}
\label{spectra}
In this section, we use the results of Section \ref{funcional} to characterize the spectrum of the problem. This characterization is used in Section \ref{signo} to determine constant sign regions, and it is also relevant for nonlinear problems, since topological methods rely on the invertibility of linear operators.

%Beyond its application to the construction of Green's functions and the solution of nonlocal boundary value problems, the previous theoretical framework also serves as the basis for the spectral analysis of the associated problems. Accordingly, this section is devoted to the study of the spectrum of both ordinary and functional differential equations. This is useful for several reasons. In particular, it allows us to determine regions where Green's functions have constant sign (see Section~\ref{signo}). It also helps us analyze the invertibility of certain operators. These properties are useful when applying topological methods and degree theory to establish the existence of solutions for nonlinear problems.

\subsection{Spectral characterization through the relation between the problem and the corresponding initial or final value problem}
Following Section \ref{funcional}, we can relate the Green's functions of differential equations with different boundary conditions. In particular, we can relate any boundary conditions to the Green's function of both the initial and final problems and, consequently, characterize its spectrum when such problems have no eigenvalues or when their eigenvalues are only due to finite-rank perturbations.

We therefore begin by stating a result which guarantees that the spectrum of the initial, respectively final, value problem is empty. Here, all the function spaces are complexified, and we say that $\lambda \in \mathbb{C}$ belongs to the spectrum of Problem \eqref{proprin1} if the problem obtained by replacing $K_n$ by $K_n-\lambda$ in \eqref{proprin1} is not uniquely solvable in $W^{n,1}(I)$ for some $\sigma \in L^1(I)$. Since the operator $u \mapsto K_nu-\lambda u+\sum_{k=1}^{l}\gamma_k\mathcal{C}_k(u)$ is a compact perturbation of $u\mapsto u^{(n)}$ from $W^{n,1}(I)$ to $L^1(I)$, and the boundary conditions are given by $n$ continuous functionals, the Fredholm alternative holds. Therefore, the spectrum coincides with the set of eigenvalues, that is, of the values of $\lambda$ for which the homogeneous problem has a nontrivial solution. For the initial and final problems, the boundary conditions are $u^{(j)}(a)=0$ and $u^{(j)}(b)=0$, $j=0,\ldots,n-1$, respectively.
\begin{lemma}
	\label{espectrovacio}
	Let $K_n$ be given by \eqref{defk} with $\eta_0=id$, $a_k \in C^{n-k}(I)$ and $\eta_k:I \rightarrow I$ measurable for $k=1, \ldots, n$. Then
	\begin{enumerate}
		\item If $a \leq \eta_k(t) \leq t$ for all $t \in I$ and all $k=1, \ldots, n$, the spectrum of the initial value problem
		\begin{equation*}
			K_nu=\sigma \, \text{in }I, \quad u^{(j)}(a)=0, \quad j=0, \ldots, n-1,
		\end{equation*}
		is empty.
		\item If $t \leq \eta_k(t) \leq b$ for all $t \in I$ and all $k=1, \ldots, n$, the spectrum of the final value problem 
		\begin{equation*}
			K_nu=\sigma \, \text{in }I, \quad u^{(j)}(b)=0, \quad j=0, \ldots, n-1,
		\end{equation*}
		is empty.
	\end{enumerate}
	In particular, both statements hold for ordinary differential equations, which correspond to $\eta_k=id$ for all $k$.
\end{lemma}
\begin{proof}
	This is a consequence of the Volterra character of the operator $K_n$ under hypothesis $1$ (see \cite{MR2319815} for the general theory). Nevertheless, we include a short proof for the sake of completeness.

	We begin by proving statement $1$.
	Fix $\lambda \in \mathbb{C}$ and $\sigma \in L^1(I)$, and let $u \in W^{n,1}(I)$ satisfy $u^{(j)}(a)=0$ for $j=0, \ldots, n-1$. Setting $v:=u^{(n)} \in L^1(I)$, the initial conditions give
	\begin{equation*}
		u^{(n-k)}(s)= \int_a^s \frac{(s-r)^{k-1}}{(k-1)!}v(r) \mathrm{d}r, \quad s \in I, \, k=1, \ldots, n.
	\end{equation*}
	Since $\eta_k(t) \leq t$ by hypothesis, all the resulting integrals are taken over subintervals of $[a,t]$, and $(K_n-\lambda)u=\sigma$ is equivalent to
	\begin{equation}
		\label{clau3}
		v(t)=\sigma(t)+\int_a^t \mathcal{K}_\lambda(t,r)v(r) \mathrm{d}r, \quad \text{a.e. }t \in I,
	\end{equation}
	where
	\begin{equation*}
		\mathcal{K}_\lambda(t,r):=\lambda \frac{(t-r)^{n-1}}{(n-1)!}-\sum_{k=1}^n a_k(t) \frac{(\eta_k(t)-r)^{k-1}}{(k-1)!}\chi_{\{r \leq \eta_k(t)\}}(r).
	\end{equation*}	 
	As the coefficients $a_k$ are bounded on $I$ and $\eta_k(I) \subset I$, there exists $M=M(\lambda)>0$ with $|\mathcal{K}_\lambda| \leq M$ on $I \times I$. Let $V_\lambda$ be the Volterra operator on $L^1(I)$ with kernel $\mathcal{K}_\lambda$. An induction on $m$ gives
	\begin{equation*}
		\big|V_\lambda^{\,m}v(t)\big|\le M^{m}\,\frac{(t-a)^{\,m-1}}{(m-1)!}\,\|v\|_{L^1},\qquad\text{hence}\qquad \big\|V_\lambda^{\,m}\big\|_{\mathcal L(L^1(I))}\le\frac{\big(M(b-a)\big)^{m}}{m!},
	\end{equation*}
	so that the spectral radius of $V_\lambda$ is zero. Consequently $I-V_\lambda$ is invertible, equation \eqref{clau3} has the unique solution $v=(I-V_\lambda)^{-1}\sigma$, and
	\begin{equation*}
		u(t)=\int_a^t \frac{(t-r)^{n-1}}{(n-1)!}v(r)\mathrm{d}r
	\end{equation*}
	is the unique solution of the problem. Since $\lambda \in \mathbb{C}$ was arbitrary, the spectrum is empty.
	
	Statement $2$ follows from statement $1$ by means of the reflection $t \rightarrow a+b-t$, which maps $I$ onto itself, exchanges the endpoints, and turns the condition $\eta_k(t) \geq t$ into $\eta_k(t) \leq t$.
\end{proof}
\begin{remark}
	Lemma \ref{espectrovacio} remains valid without the assumption $\eta_0=id$, provided that $\eta_0$ is an increasing bi-Lipschitz homeomorphism of $I$ onto itself and the inequalities $1$ and $2$ are replaced, respectively, by
	\begin{equation*}
		a\le \eta_k(t)\le \eta_0(t)\ \text{ and }\ t\le \eta_0(t),
		\qquad\text{and}\qquad
		\eta_0(t)\le \eta_k(t)\le b\ \text{ and }\ \eta_0(t)\le t,
	\end{equation*}
	for all $t \in I$ and $k=1, \ldots,n$.
	It suffices to apply Lemma \ref{espectrovacio} after the change of independent variable $\tau=\eta_0(t)$.
\end{remark}
\begin{remark}
	\label{difespectro}
	It is worth noting that, although the spectra of the initial or the final value problems are empty for the functional differential equations covered by Lemma \ref{espectrovacio}, this is no longer true in general. We illustrate this by means of the following modification of Hill's equation.
	\begin{equation}
		\label{ejemploab}
		u''(t)+Mu(0)-\lambda u(t)=\sigma(t), \quad t \in [-1,1], \quad u(-1)=u'(-1)=0.
	\end{equation}
	Let $\lambda=-m^2$ with $m\in\mathbb{R}\setminus\{0\}$, and let $G$ be the Green's function of \eqref{ejemploab} with $M=0$, which exists by Lemma \ref{espectrovacio}.
	 Hence, writing $Mu(0)$ as the rank-one term $\gamma_1\mathcal{C}_1(u)$ with $\gamma_1=M$, $\mathcal{C}_1(u)=u(0)$,  \cite[Theorem 3.1]{cabada2026explicit} shows that, whenever $1+M\int_{-1}^1G(0,r)\,dr\neq0$, the Green's function $H$ of Problem \eqref{ejemploab} is given by
	\begin{equation*}
		H(t,s)=G(t,s)-M \frac{G(0,s)}{1+M \int_{-1}^1 G(0,r) \mathrm{dr}}\int_{-1}^1 G(t,r) \mathrm{d}r,
	\end{equation*}
	and that $\lambda=-m^2$ belongs to the spectrum of \eqref{ejemploab} if and only if 
	\begin{equation*}
		M=-\frac{1}{\int_{-1}^{1}{G(0,s) \mathrm{d}s}}=\frac{m^2}{-1+\cos{(m)}}.
	\end{equation*}
	
	Another interesting example can be the problem
	\begin{equation*}
		u''(t)+M\int_{-1}^{1}u(s) \mathrm{d}s-\lambda u(t)=\sigma(t), \quad t \in [-1,1], \quad u(-1)=0, \, u'(-1)=0.
	\end{equation*}
	In this case, $\lambda=-m^2$ belongs to the spectrum if and only if
	\begin{equation*}
		M=-\frac{m^3}{2m-\sin{(2m)}},
	\end{equation*}
	so it is nonempty.
\end{remark}

We consider a boundary value problem of the type introduced in Problem \eqref{proprin1}.

\begin{theorem}[Spectral characterization]
	\label{teoremaespectral}
	Assume that $\eta_j(a)=a$ for $j=1, \ldots, n-1$. For $\lambda \in \mathbb{C}$, consider Problem \eqref{proprin1} with $K_n$ replaced by $K_n-\lambda$, and let $D_i(u)=u^{(i)}(a)+V_{i+1}(u)-\mathcal{N}_i(u)$, $i=0, \ldots, n-1$.
	\begin{enumerate}
		\item[(i)] Let $G_\lambda$ be the Green's function of the corresponding homogeneous initial problem, whenever it exists, and let $A(\lambda)$ be the matrix given by \eqref{formaa} with $G=G_\lambda$ (with the convention of Remark \ref{respuestadelta}). If $\lambda$ is not an eigenvalue of the initial problem, then $\lambda$ is an eigenvalue of \eqref{proprin1} if and only if $\det(A(\lambda)+I_n)=0$.
		\item[(ii)] Assume, moreover, that hypothesis $1$ of Lemma \ref{espectrovacio} holds, and let $G^0_\lambda$ be the Green's function of the initial problem
		\begin{equation*}
			K_nu-\lambda u=\sigma \, \text{ in }I, \quad u^{(i)}(a)=0, \quad i=0, \ldots, n-1,
		\end{equation*}
		which exists for every $\lambda \in \mathbb{C}$ by Lemma \ref{espectrovacio}. Let
		\begin{equation}
			\label{matrizampliada}
			\mathcal{A}(\lambda)=\begin{pmatrix} A^0(\lambda) & P(\lambda)\\ R(\lambda) & E(\lambda)\end{pmatrix}
		\end{equation}
		be the $(n+l)\times(n+l)$ matrix such that $A^0(\lambda)$ is given by \eqref{formaa} with $G=G^0_\lambda$ and, for $i,j \in \{1,\ldots,n\}$ and $p,q \in \{1,\ldots,l\}$,
		\begin{equation*}
			P_{iq}=D_{i-1}\left(\int_a^b G^0_\lambda(\cdot,s)\,\gamma_q(s)\,\mathrm{d}s\right), \qquad E_{pq}=\mathcal{C}_p\left(\int_a^b G^0_\lambda(\cdot,s)\,\gamma_q(s)\,\mathrm{d}s\right),
		\end{equation*}
		\begin{equation*}
			R_{pj}=-\sum_{m=j}^{n} \sum_{r=0}^{m-j} (-1)^r \, \Gamma_{j-1,m,r}(a)\,\mathcal{C}_p\left(\left.\frac{\partial^r}{\partial s^r}G^0_\lambda(\cdot,s)\right|_{s=a}\right),
		\end{equation*}
		where the derivatives with respect to $s$ at $s=a$ are understood as in Remark \ref{respuestadelta}. Then $\lambda$ is an eigenvalue of \eqref{proprin1} if and only if $\det(\mathcal{A}(\lambda)+I_{n+l})=0$, and the corresponding eigenfunctions are exactly the functions
		\begin{equation}
			\label{autofunciones}
			u(t)=\sum_{j=1}^n \sum_{i=0}^{j-1}\sum_{r=0}^{j-1-i} (-1)^r \Gamma_{i,j,r}(a)\,c_i \left.\frac{\partial^r}{\partial s^r}G^0_\lambda (t,s) \right|_{s=a}-\sum_{q=1}^{l} d_q \int_a^b G^0_\lambda(t,s)\,\gamma_q(s)\,\mathrm{d}s,
		\end{equation}
		with $(c_0,\ldots,c_{n-1},d_1,\ldots,d_l)^T \in \ker(\mathcal{A}(\lambda)+I_{n+l})\setminus\{0\}$. Here, the first term in \eqref{autofunciones} is $\sum_{i=0}^{n-1}c_i\,w_{I,\lambda}^i(t)$, where $w_{I,\lambda}^0,\ldots,w_{I,\lambda}^{n-1}$ are the fundamental solutions of the equation $K_nu-\lambda u=0$, given by the expressions of Section~\ref{fundamental} with $G_I=G^0_\lambda$. Similarly, $\lambda$ is an eigenvalue of the initial problem \eqref{inicialnolocalfuncional} with $D_i=0$ if and only if $\det(E(\lambda)+I_l)=0$.
	\end{enumerate}
	In particular, under the assumptions of (ii), the spectrum of \eqref{proprin1} is exactly the zero set of the entire function $\lambda \mapsto \det(\mathcal{A}(\lambda)+I_{n+l})$, which reduces to $\det(A(\lambda)+I_n)$ when $\gamma_k=0$ for all $k$.
\end{theorem}
\begin{proof}
	(i) If $\det{(A(\lambda)+I_n)}\neq 0$, Theorem \ref{greeninicial} gives unique solvability. Conversely, let $c=(c_0, \ldots, c_{n-1})^T \in \ker{(A(\lambda)+I_n) \setminus \{0\}}$ and
	\begin{equation*}
		u(t)=\sum_{j=1}^n \sum_{i=0}^{j-1}\sum_{r=0}^{j-1-i} (-1)^r \Gamma_{i,j,r}(a)c_i \left.\frac{\partial^r}{\partial s^r}G_\lambda (t,s) \right|_{s=a}.
	\end{equation*}
	By Lemma \ref{unicidad} and Remark \ref{respuestadelta}, $u$ solves the homogeneous equation with $u^{(i)}(a)=c_i$, and
	\begin{equation*}
		(D_0(u), \ldots, D_{n-1}(u))^T=-A(\lambda)c=c.
	\end{equation*}
	Hence $u$ is a solution of the homogeneous Problem \eqref{proprin1}, and $u \neq 0$ since $u^{(i)}(a)=c_i$ and $c \neq 0$.

	(ii) Let $u$ be a solution of the homogeneous Problem \eqref{proprin1} with $K_n-\lambda$ instead of $K_n$, and set $c_i:=u^{(i)}(a)=D_i(u)$, $i=0,\ldots,n-1$, and $d_q:=\mathcal{C}_q(u)$, $q=1,\ldots,l$. Then $u$ solves $K_nu-\lambda u=-\sum_{q=1}^{l}d_q\gamma_q$ with $u^{(i)}(a)=c_i$ so, by Lemma \ref{unicidad} and Remark \ref{respuestadelta} applied to $G^0_\lambda$ (as in \eqref{primera}), $u$ is given by \eqref{autofunciones}. Applying $D_m$, $m=0,\ldots,n-1$, and $\mathcal{C}_p$, $p=1,\ldots,l$, to \eqref{autofunciones}, and taking into account that $D_m(u)=c_m$ and $\mathcal{C}_p(u)=d_p$, we obtain $(\mathcal{A}(\lambda)+I_{n+l})(c,d)^T=0$. Conversely, if $(c,d)^T \in \ker(\mathcal{A}(\lambda)+I_{n+l})$, the function $u$ given by \eqref{autofunciones} satisfies $K_nu-\lambda u=-\sum_{q=1}^{l}d_q\gamma_q$ and $u^{(i)}(a)=c_i$, and the same computation gives $D_i(u)=c_i$ and $\mathcal{C}_q(u)=d_q$. Hence $V_{i+1}(u)=\mathcal{N}_i(u)$ and $K_nu-\lambda u+\sum_{q=1}^{l}\gamma_q\,\mathcal{C}_q(u)=0$, that is, $u$ solves the homogeneous Problem \eqref{proprin1}. Moreover, if $u \equiv 0$, then $c_i=u^{(i)}(a)=0$ and $d_q=\mathcal{C}_q(u)=0$. The statement for the initial problem follows in the same way, with $c=0$. Finally, since the kernel $\mathcal{K}_\lambda$ in the proof of Lemma \ref{espectrovacio} depends affinely on $\lambda$, the function $G^0_\lambda$, and hence $\det(\mathcal{A}(\lambda)+I_{n+l})$, depend analytically on $\lambda \in \mathbb{C}$.
\end{proof}

\begin{remark}
	\label{finalespectral}
	An analogous result, for both parts of Theorem \ref{teoremaespectral}, holds for the final value problem, replacing Theorems \ref{equivalenciainicial} and \ref{greeninicial} by Theorems \ref{equivalenciafinal} and \ref{greenfinal}, and hypothesis $1$ of Lemma \ref{espectrovacio} by hypothesis $2$.
\end{remark}

\begin{example}
	\label{exemplonolema}
As an example, let us consider the periodic case. To this end, we study the following problem:
\begin{equation}
	\left\{
	\begin{aligned}
		K_n u(t)+\sum_{k=1}^l \gamma_k(t)\mathcal{C}_k(u) &= \sigma(t), \quad && t \in I, \\
		u^{(i)}(a) &= u^{(i)}(b), \quad && i = 0, \ldots, n-1,
	\end{aligned}
	\right.
	\label{periodicogenerico}
\end{equation}
Let $A=(a_{ij})_{n \times n}$ be given by
\begin{equation}
	a_{i,j} = -\sum_{m=j}^n \sum_{r=0}^{m-j}(-1)^r \Gamma_{j-1,m,r}(a)\,\frac{\partial^{i-1}}{\partial t^{i-1}}\left.\left(\left.\frac{\partial^r}{\partial s^r}G_I(t,s)\right|_{s=a}\right)\right|_{t=b},
\end{equation}
where $G_I$ denotes the Green's function of the corresponding initial value problem. Then, by Theorems \ref{equivalenciainicial} and \ref{greeninicial}, provided that $\det({A+I_n}) \neq 0$ we obtain that the Green's function $G_P$ of Problem \eqref{periodicogenerico} is given by
\begin{equation*}
	G_P(t,s)=G_I(t,s)+\sum_{j=1}^{n}\sum_{i=0}^{j-1}\sum_{r=0}^{j-1-i}\sum_{k=1}^n (-1)^{r}\, \Gamma_{i,j,r}(a)\left.\frac{\partial^r}{\partial s^r}G_I(t,s)\right|_{s=a}\,\tilde{a}_{i+1,k} \,\left.\frac{\partial^{k-1}}{\partial t^{k-1}}G_I(t,s)\right|_{t=b},
\end{equation*}
with $\tilde{A}=\left(\tilde{a}_{ij} \right)_{n \times n}$ denoting the inverse of matrix $A+I_n$. 

If we consider the particular case given by the problem:
\begin{equation}
	\left\{
	\begin{aligned}
		u''(t)+\alpha(t)u(\eta(t))+\sum_{k=1}^l \gamma_k(t)\mathcal{C}_k(u) &= \sigma(t), \quad && t \in I, \\
		u(a) = u(b), \, u'(a)&=u'(b),
	\end{aligned}
	\right.
	\label{perparticular}
\end{equation}
we have that, whenever
\begin{equation*}
	\det{(A_I+I_2)}= \left(1+\frac{\partial}{\partial s}G_I(b,a) \right)\left(1-\frac{\partial}{\partial t}G_I(b,a) \right)+G_I(b,a)\frac{\partial^2}{\partial s \partial t}G_I(b,a) \neq 0,
\end{equation*}
then
\begin{equation*}
	\begin{aligned}
	G_P(t,s)&=G_I(t,s)-\frac{G_I(b,s)}{\det(A_I+I_2)}\left(\left(1-\frac{\partial}{\partial t}G_I(b,a) \right)\frac{\partial}{\partial s}G_I(t,a)+G_I(t,a)\frac{\partial^2}{\partial s \partial t}G_I(b,a) \right)\\
	& \quad +\frac{\frac{\partial}{\partial t}G_I(b,s)}{\det(A_I+I_2)}\left(G_I(t,a)\left( 1+\frac{\partial}{\partial s}G_I(b,a)\right)-G_I(b,a)\frac{\partial}{\partial s}G_I(t,a) \right).
	\end{aligned}
\end{equation*}
Thus, we recover the same expression as in \cite[Theorem 3.4]{MR4654441}. However, the result is more general and allows us to deal with functional equations.

In the particular case of Hill's equation, or whenever we are under hypothesis $1$ of Lemma \ref{espectrovacio}, we can directly conclude (as in \cite[Theorem 3.7]{MR4654441}) that the periodic spectrum $\Lambda_p$ is given by
\begin{equation*}
	\begin{aligned}
	\Lambda_p&=\left\{\lambda \in \mathbb{C} : \left(1+\frac{\partial}{\partial s}G_{I,\lambda}(b,a) \right) \left( 1-\frac{\partial}{\partial t}G_{I,\lambda}(b,a)\right)+G_{I,\lambda}(b,a)\frac{\partial^2}{\partial s \partial t}G_{I,\lambda}(b,a)=0\right\} \\
	&=\left\{\lambda \in \mathbb{C} :1-w_{I,\lambda}^0(b)-(w_{I,\lambda}^1)'(b)+W_\lambda(b)=0\right\},
	\end{aligned}
\end{equation*}
where $G_{I,\lambda}$ is the Green's function of the initial problem for $u''+\alpha(t)u(\eta(t))-\lambda u=\sigma$ and $W_\lambda=w_{I,\lambda}^0(w_{I,\lambda}^1)'-w_{I,\lambda}^1(w_{I,\lambda}^0)'$. In the second equality we have used Example \ref{fundamentalhill}. For Hill's equation, $W_\lambda=1$ and the condition reduces to $2-w_{I,\lambda}^0(b)-(w_{I,\lambda}^1)'(b)=0$ (which is the classical characterization of the periodic spectrum of Hill's equation).

However, in view of the above, in the general case in which hypothesis $1$ of Lemma \ref{espectrovacio} is not satisfied, as occurs, for instance, in Remark \ref{difespectro}, we conclude that
\begin{equation*}
	\Lambda_p \setminus \Lambda_I = \tilde{\Lambda},
\end{equation*}
where
\begin{equation*}
	\tilde{\Lambda}=\left\{\lambda \in \mathbb{C}\setminus\Lambda_I : \left(1+\frac{\partial}{\partial s}G_{I,\lambda}(b,a) \right) \left( 1-\frac{\partial}{\partial t}G_{I,\lambda}(b,a)\right)+G_{I,\lambda}(b,a)\frac{\partial^2}{\partial s \partial t}G_{I, \lambda}(b,a)=0\right\}
\end{equation*}
and $\Lambda_I$ is the spectrum of the initial problem.
\end{example}

\section{Eigenvalue characterization for the constant sign Green's functions of $(n-k,k)$ functional problems}
\label{signo}

The results of the previous sections can be combined with a recent result of Labovskiy \cite{MR4840119} in order to determine, in an exact and computable way, the regions where the Green's functions of a wide class of functional problems have constant sign. In \cite{MR4840119}, this question is reduced to the knowledge of three eigenvalues of auxiliary boundary value problems.% However, these eigenvalues are characterized there as the inverses of the spectral radii of certain positive compact operators and, in general, they can only be estimated by means of differential or integral inequalities. 
In this section, we show that the distributional approach developed in Section~\ref{funcional}, together with Theorem~\ref{teoremaespectral}, allows us to obtain all of them exactly from the Green's function of the initial problem.%, as the zeros of explicit entire functions constructed from the Green's function of the initial problem alone. These functions are principal minors of a single matrix built from that Green's function. Thus, the constant sign regions for the Green's functions of all $(n-k,k)$ problems can be determined simultaneously. In the Volterra case, the relevant functions reduce to the leading principal minor of an $n \times n$ matrix. We also show that, unlike in the ordinary differential equation setting, the eigenvalues corresponding to the initial and final problems may be finite and may therefore contribute to determining the constant sign region. 

Let $n\ge2$, $1\le k\le n-1$, and consider the two-point $(n-k,k)$ boundary value problem
\begin{equation}\label{eq:511-main}
	\left\{
	\begin{aligned}
		(-1)^{k+1}u^{(n)}(t)-\lambda\, Q u(t)&=\sigma(t), \quad t\in I,\\[4pt]
		B_k u&=0, 
	\end{aligned}
	\right.
\end{equation}
where $\lambda\in\mathbb{R}$,
\begin{equation*}
Qu(t):=\int_a^b u(s)\,d_s r(t,s),
\end{equation*}
and, for $j\in\{0,1,\dots,n\}$,
\begin{equation*}
B_j u:=\big(u(a),u'(a),\dots,u^{(n-j-1)}(a),\,u(b),u'(b),\dots,u^{(j-1)}(b)\big),
\end{equation*}
that is, $B_j$ imposes $n-j$ conditions at $t=a$ and $j$ conditions at $t=b$. Following \cite{MR4840119}, we assume:
\begin{itemize}
	\item[(H1)] For a.e. $t\in I$, the function $r(t,\cdot)$ is non-decreasing and satisfies $r(t,a)=0$. Moreover, for every $s\in I$, the function $r(\cdot,s)$ is measurable, $r(\cdot,b)\in L^1(I)$ and $r(\cdot,b)\not\equiv0$.
	\item[(H2)] If $k=n-1$, then $r(t,a^+)=r(t,a)$ for every $t\in I$, whereas, if $k=1$, then $r(t,b^-)=r(t,b)$ for $t\in I$.
\end{itemize}

For $j\in\{0,\dots,n\}$, we denote by $\lambda_j$ the least positive eigenvalue of the problem
\begin{equation}\label{eq:511-eig}
	(-1)^j u^{(n)}(t)-\lambda\, Qu(t)=0,\quad t\in I,\qquad B_ju=0,
\end{equation}
with the convention $\lambda_j:=+\infty$ if there is no such eigenvalue. Note that, unlike in the definition of spectrum given in Section~\ref{spectra}, here $\lambda$ multiplies the functional term $Qu$. Note also that $\lambda_0$ and $\lambda_n$ are the least positive eigenvalues of the initial and of the final problems associated with \eqref{eq:511-eig}, respectively.

We recall that a function $G(t,s)$ is said to be $(n-k,k)$-negative if, for every $\sigma\in L^1(I)$ such that $\sigma\ge0$ and $\sigma\not\equiv0$, there exists $\varepsilon>0$ for which
\begin{equation*}
\int_a^b G(t,s)\sigma(s)\,ds\le-\varepsilon\,(t-a)^{n-k}(b-t)^k,\qquad t\in I.
\end{equation*}
%The following result has been proved in \cite[Theorems~4.1 and~4.2, Remarks~4.1 and~4.5]{MR4840119}.

The following result has been proved in \cite[Theorems~4.1 and~4.2 and Remark~4.5]{MR4840119} for $\lambda\ge0$ and, for $\lambda<0$, it can be deduced from these results and \cite[Theorem~3.1, Lemma~3.2 and Remark~4.1]{MR4840119}, as we explain after the statement.
\begin{theorem}[\cite{MR4840119}]\label{thm:511-Lab}
	Assume that (H1) and (H2) hold, let $G(t,s,\lambda)$ be the Green's function of Problem \eqref{eq:511-main}, and let
	\begin{equation*}
	\mathrm{Z}(t,s,\lambda):=\frac{G(t,s,\lambda)}{(s-a)^k\,(b-s)^{n-k}}.
	\end{equation*}
	Then $G(\cdot,\cdot,\lambda)$ exists, is $(n-k,k)$-negative and satisfies the boundary inequalities
	\begin{equation}\label{eq:511-bdry}
		(-1)^k\,\frac{\partial^k\mathrm{Z}}{\partial t^k}(b,a^+,\lambda)<0,\qquad \frac{\partial^{n-k}\mathrm{Z}}{\partial t^{n-k}}(a,b^-,\lambda)<0,
	\end{equation}
	if and only if
	\begin{equation}\label{eq:511-interval}
		-\lambda_k<\lambda<\min\{\lambda_{k-1},\lambda_{k+1}\}.
	\end{equation}
	Moreover, $G(\cdot,\cdot,\lambda)$ is still nonpositive for $\lambda=\min\{\lambda_{k-1},\lambda_{k+1}\}$.
\end{theorem}
For $\lambda<0$, it follows from \cite[Theorem~3.1 and Remark~4.1]{MR4840119} that $G(\cdot,\cdot,\lambda)$ exists and is $(n-k,k)$-negative if and only if $\lambda>-\lambda_k$. In this case, the inequalities \eqref{eq:511-bdry} follow from those for $\lambda=0$, since $G(t,s,\lambda)\le G(t,s,0)$, as can be seen by writing \eqref{eq:511-main} as $u=G_0\sigma+\lambda G_0Qu$, where $G_0\le0$ is the Green's operator for $\lambda=0$, and expanding in Neumann series, which converges by \cite[Lemma~3.2]{MR4840119}.

Theorem \ref{thm:511-Lab} reduces the constant sign of the Green's function to the knowledge of the three numbers $\lambda_{k-1}$, $\lambda_k$ and $\lambda_{k+1}$. In \cite{MR4840119}, each $\lambda_j$ is characterized as the inverse of the spectral radius of the positive compact operator $QH_j$, where $H_j$ is the Green's operator of the problem $(-1)^ju^{(n)}=z$, $B_ju=0$, and it is estimated by means of integral inequalities (see \cite[Theorem~3.1 and Section~5.1]{MR4840119}). With this approach, the exact values of $\lambda_j$ are, in general, out of reach. We now show that the results of the previous sections provide them explicitly.

Throughout the rest of this section, we assume that the functional term splits as $Q=Q_V+Q_F$, where
\begin{equation}\label{eq:511-split}
	Q_Vu(t)=\int_{[a,t]}u(s)\,d_s r_V(t,s),\qquad Q_Fu(t)=\sum_{p=1}^N\gamma_p(t)\,\mathcal{C}_p(u),\qquad \mathcal{C}_p(u):=\int_a^b u(s)\,d\psi_p(s).
\end{equation}
Here, $r_V$ satisfies (H1) and, for a.e. $t\in I$, the measure $d_s r_V(t,\cdot)$ is supported in $[a,t]$, that is, $Q_V$ is of Volterra type. We assume that the functions $\gamma_p\in L^1(I)$ are non-negative and the functions $\psi_p$ are non-decreasing with $\psi_p(a)=0$, so that $r(t,s)=r_V(t,s)+\sum_{p=1}^N\gamma_p(t)\psi_p(s)$ satisfies (H1). Typical examples are delays and pantograph-type terms in $Q_V$, and point evaluations and degenerate kernels in $Q_F$ (see Remark~\ref{rem:511-scope}). The case $N=0$ corresponds to a purely Volterra functional term.

For $\nu\in\mathbb{R}$, we consider the initial problem
\begin{equation}\label{eq:511-VIP}
	u^{(n)}(t)-\nu\,Q_Vu(t)=\sigma(t),\quad t\in I,\qquad u^{(i)}(a)=0,\quad i=0,\dots,n-1.
\end{equation}
Arguing as in the proof of Lemma~\ref{espectrovacio}, Problem \eqref{eq:511-VIP} is equivalent to a Volterra integral equation for $v=u^{(n)}$, whose kernel is now bounded by $|\nu|\,(b-a)^{n-1}\,r_V(t,b)/(n-1)!$, which is an integrable function of $t$. Hence the corresponding Volterra operator has spectral radius zero, Problem \eqref{eq:511-VIP} is uniquely solvable for every $\nu\in\mathbb{C}$, and its Green's function, which we denote by $G_V(t,s;\nu)$, depends analytically on $\nu\in\mathbb{C}$. Since $Q_V$ is a zero-order term, the results of Sections~\ref{funcional} and~\ref{fundamental} apply without changes. In particular, the fundamental solutions $y_0(\cdot;\nu),\dots,y_{n-1}(\cdot;\nu)$ of the equation $u^{(n)}-\nu\,Q_Vu=0$, defined by $y_q^{(i)}(a;\nu)=\delta_{iq}$, are obtained from $G_V$ alone: since the only nonzero coefficients $\Gamma_{i,j,r}(a)$ given by \eqref{Gamma} are $\Gamma_{n-1-r,n,r}(a)=1$, the expression of $w_I^q$ obtained in Section~\ref{fundamental} gives
\begin{equation}\label{eq:511-fund}
	y_{n-1-r}(t;\nu)=(-1)^r\,\frac{\partial^r}{\partial s^r}G_V(t,s;\nu)\Big|_{s=a},\qquad r=0,\dots,n-1,
\end{equation}
where, as in Remark~\ref{respuestadelta}, the derivatives at $s=a$ are computed before letting $t\to a^+$.

As in Theorem~\ref{teoremaespectral}(ii), we now collect all the information needed below in a single matrix built from $G_V$. We call \emph{characteristic matrix} of the problem the $(n+N)\times(n+N)$ matrix
\begin{equation}\label{eq:511-bigW}
	\mathbb{W}(\nu):=\left(
	\begin{array}{c|c}
		W(\nu) & P(\nu)\\[2pt]
		\hline
		R(\nu) & E(\nu)
	\end{array}
	\right),
\end{equation}
whose blocks are given by
\begin{equation}\label{eq:511-W}
	W(\nu):=\left(\frac{\partial^{\,i+j}G_V}{\partial t^i\,\partial s^j}(b,a;\nu)\right)_{i,j=0}^{n-1},
\end{equation}
\begin{equation*}
P(\nu):=\left(\nu\int_a^b\frac{\partial^iG_V}{\partial t^i}(b,\tau;\nu)\,\gamma_p(\tau)\,d\tau\right)_{\substack{0\le i\le n-1\\1\le p\le N}},\qquad
R(\nu):=\left(\mathcal{C}_p\Big(\frac{\partial^jG_V}{\partial s^j}(\cdot,a;\nu)\Big)\right)_{\substack{1\le p\le N\\0\le j\le n-1}},
\end{equation*}
\begin{equation*}
E(\nu):=\left(\nu\,\mathcal{C}_{p'}\Big(\int_a^bG_V(\cdot,\tau;\nu)\,\gamma_p(\tau)\,d\tau\Big)-\delta_{p'p}\right)_{\substack{1\le p'\le N\\1\le p\le N}},
\end{equation*}
where the derivatives with respect to $s$ at $s=a$ are understood as in Remark~\ref{respuestadelta}. In the block $W(\nu)$, the rows correspond to the derivatives with respect to $t$ at the right endpoint $t=b$, and the columns to the derivatives with respect to $s$ at the left endpoint $s=a$. By \eqref{eq:511-fund}, its columns are, up to the sign, the derivatives at $t=b$ of the fundamental solutions $y_{n-1},\dots,y_0$. The last $N$ rows and columns come from the finite-rank part $Q_F$, and they do not appear when $N=0$.

For $m\in\{0,\dots,n\}$, we denote by $\mathfrak{D}_m(\nu)$ the principal minor of $\mathbb{W}(\nu)$ formed by its first $m$ rows and columns together with its last $N$ rows and columns, that is, the determinant of the $(m+N)\times(m+N)$ matrix obtained from $\mathbb{W}(\nu)$ by deleting its rows $m+1,\dots,n$ and its columns with the same indices, which correspond to $i,j=m,\dots,n-1$ in \eqref{eq:511-W}. In particular, $\mathfrak{D}_0(\nu)=\det E(\nu)$ (with $\mathfrak{D}_0:=1$ if $N=0$) and, when $N=0$, $\mathfrak{D}_m(\nu)$ is the leading principal minor of order $m$ of $W(\nu)$. The following theorem is the main result of this section.

\begin{theorem}\label{thm:511-main}
	Assume that $Q=Q_V+Q_F$ is as in \eqref{eq:511-split}. Then:
	\begin{enumerate}
		\item[(i)] For every $m\in\{0,\dots,n\}$, $\mathfrak{D}_m$ is an entire function of $\nu$, real-valued on $\mathbb{R}$, and $\mathfrak{D}_m(0)\neq0$.
		\item[(ii)] For every $m\in\{0,\dots,n\}$ and $\lambda\in\mathbb{R}$, $\lambda$ is an eigenvalue of Problem \eqref{eq:511-eig} with $j=m$ if and only if $\mathfrak{D}_m\big((-1)^m\lambda\big)=0$. Consequently,
		\begin{equation}\label{eq:511-lambdam}
			\lambda_m=\min\big\{\lambda>0:\ \mathfrak{D}_m\big((-1)^m\lambda\big)=0\big\}.
		\end{equation}
		\item[(iii)] If, moreover, (H2) holds, then the Green's function of Problem \eqref{eq:511-main} exists, is $(n-k,k)$-negative and satisfies \eqref{eq:511-bdry} if and only if
		\[
		-\lambda_k<\lambda<\min\{\lambda_{k-1},\lambda_{k+1}\},
		\]
		where $\lambda_{k-1}$, $\lambda_k$ and $\lambda_{k+1}$ are given by \eqref{eq:511-lambdam}. That is, $\lambda_k$ is the first positive zero of $\mu\mapsto\mathfrak{D}_k\big((-1)^k\mu\big)$, and $\min\{\lambda_{k-1},\lambda_{k+1}\}$ is the first positive zero of
		\[
		\mu\longmapsto\mathfrak{D}_{k-1}\big((-1)^{k+1}\mu\big)\,\mathfrak{D}_{k+1}\big((-1)^{k+1}\mu\big).
		\]
	\end{enumerate}
\end{theorem}

\begin{proof}
	(i) The solution operator of Problem \eqref{eq:511-VIP} is an entire function of $\nu$ with values in the space of bounded linear operators from $L^1(I)$ to $W^{n,1}(I)$. Therefore, by \eqref{eq:511-fund}, the functions $\frac{\partial^jG_V}{\partial s^j}(\cdot,a;\nu)$, $j=0,\dots,n-1$, and $\int_a^bG_V(\cdot,\tau;\nu)\,\gamma_p(\tau)\,d\tau$, $p=1,\dots,N$, are entire $W^{n,1}(I)$-valued functions of $\nu$. Since the entries of $\mathbb{W}(\nu)$ are obtained by applying continuous linear functionals on $W^{n,1}(I)$ to these functions, $\mathfrak{D}_m$ is an entire function, which is clearly real-valued on $\mathbb{R}$. For $\nu=0$, we have $G_V(t,s;0)=(t-s)^{n-1}/(n-1)!$ for $a\le s\le t\le b$, $P(0)=0$ and $E(0)=-I_N$, so that
	\begin{equation*}
	\mathfrak{D}_m(0)=(-1)^N\det\left(\frac{\partial^{\,i+j}G_V}{\partial t^i\,\partial s^j}(b,a;0)\right)_{i,j=0}^{m-1}\neq0,
	\end{equation*}
	because the problem $u^{(n)}=0$, $B_mu=0$, has only the trivial solution.
	
	(ii) Let $\nu=(-1)^m\lambda$. Then Problem \eqref{eq:511-eig} with $j=m$ can be written as
	\begin{equation*}
	u^{(n)}(t)-\nu\,Q_Vu(t)=\nu\sum_{p=1}^N\gamma_p(t)\,\mathcal{C}_p(u),\quad t\in I,\qquad B_mu=0,
	\end{equation*}
	which has the structure considered in Theorem~\ref{teoremaespectral}(ii), with the Volterra operator $u^{(n)}-\nu\,Q_V$ instead of $K_n$ and the finite-rank terms $-\nu\,\gamma_p\,\mathcal{C}_p$. Arguing as in the proof of that result, with $d_p:=\mathcal{C}_p(u)$, any solution satisfies $u=\sum_{q=0}^{n-1}u^{(q)}(a)\,y_q(\cdot;\nu)+\nu\sum_{p=1}^N d_p\int_a^bG_V(\cdot,\tau;\nu)\,\gamma_p(\tau)\,d\tau$. Since the first $n-m$ conditions in $B_mu=0$ give $u^{(q)}(a)=0$ for $q=0,\dots,n-m-1$, only the terms with $y_{n-m},\dots,y_{n-1}$ remain and, writing them by means of \eqref{eq:511-fund} with $c_j:=(-1)^j\,u^{(n-1-j)}(a)$, it follows that the solutions of this problem are exactly the functions
	\begin{equation*}
	u=\sum_{j=0}^{m-1}c_j\,\frac{\partial^jG_V}{\partial s^j}(\cdot,a;\nu)+\nu\sum_{p=1}^N d_p\int_a^bG_V(\cdot,\tau;\nu)\,\gamma_p(\tau)\,d\tau,
	\end{equation*}
	where $(c,d)$ solves the homogeneous linear system given by the remaining $m$ conditions $u^{(i)}(b)=0$, $i=0,\dots,m-1$, and the $N$ identities $\mathcal{C}_{p'}(u)-d_{p'}=0$, $p'=1,\dots,N$. The matrix of this system is exactly the principal submatrix of $\mathbb{W}(\nu)$ that defines $\mathfrak{D}_m(\nu)$ and, since the functions $\frac{\partial^jG_V}{\partial s^j}(\cdot,a;\nu)$ are linearly independent, $u\equiv0$ only if $(c,d)=0$. Therefore, Problem \eqref{eq:511-eig} with $j=m$ has a nontrivial solution if and only if $\mathfrak{D}_m(\nu)=0$, which proves \eqref{eq:511-lambdam}.
	
	(iii) It is a direct consequence of (ii) and Theorem~\ref{thm:511-Lab}.
\end{proof}

When the functional term is of Volterra type, all the information is contained in the $n\times n$ block $W(\nu)$, and Theorem~\ref{thm:511-main} takes a particularly simple form.

\begin{corollary}\label{cor:511-volterra}
	Assume that $N=0$, that is, $Q=Q_V$ is of Volterra type, and let $D_m(\nu)$ be the leading principal minor of order $m$ of the matrix $W(\nu)$ given in \eqref{eq:511-W}, $m=1,\dots,n$. Then $\lambda_0=+\infty$ and
	\[
	\lambda_m=\min\big\{\lambda>0:\ D_m\big((-1)^m\lambda\big)=0\big\},\qquad m=1,\dots,n.
	\]
	In particular, if (H1) and (H2) hold, the constant sign of the Green's functions of all the problems \eqref{eq:511-main}, $k=1,\dots,n-1$, is determined by the zeros of the leading principal minors of the single matrix $W(\nu)$.
\end{corollary}

\begin{proof}
	It suffices to apply Theorem~\ref{thm:511-main} with $N=0$, in which case $\mathfrak{D}_0=1$ and $\mathfrak{D}_m=D_m$ for $m=1,\dots,n$.
\end{proof}

%It is worth pointing out some consequences of the previous results. 
Looking at these results, a few consequences stand out. First, the three eigenvalues involved in Theorem~\ref{thm:511-Lab} are computed exactly, without any estimation of spectral radii. Second, the constant sign regions of the $n-1$ problems \eqref{eq:511-main}, $k=1,\dots,n-1$, are obtained at once from the characteristic matrix $\mathbb{W}(\nu)$, which only depends on the Green's function of the initial problem. Third, the last minor $D_n(\nu)=\det W(\nu)$ is, up to the sign, the Wronskian at $t=b$ of the fundamental system $y_0,\dots,y_{n-1}$. For ordinary differential equations it never vanishes, but for functional equations it may vanish, so that the eigenvalue $\lambda_n$ of the final problem may be finite and may even determine the constant sign region. Finally, the $N$ additional rows and columns of $\mathbb{W}(\nu)$ account for the part of the functional term which is not of Volterra type, and they are responsible for the possible finiteness of the eigenvalue $\lambda_0$ of the initial problem.% (see Example~\ref{ex:511-point}).

\begin{remark}\label{rem:511-bdry}
	The boundary inequalities \eqref{eq:511-bdry} have a simple interpretation in our framework. The limits $\lim_{s\to a^+}G(t,s,\lambda)/(s-a)^k$ and $\lim_{s\to b^-}G(t,s,\lambda)/(b-s)^{n-k}$, which are used in \cite[Lemmas~2.4--2.6]{MR4840119}, are, up to constant factors, the responses of Problem \eqref{eq:511-main} to the Dirac distributions $\delta_a^{(k)}$ and $\delta_b^{(n-k)}$, in the sense of Section~\ref{funcional}. By Cramer's rule, the two quantities in \eqref{eq:511-bdry} are then nonzero multiples of $\mathfrak{D}_{k+1}(\nu)/\mathfrak{D}_k(\nu)$ and $\mathfrak{D}_{k-1}(\nu)/\mathfrak{D}_k(\nu)$, respectively, with $\nu=(-1)^{k+1}\lambda$, so that they vanish exactly at the zeros of $\mathfrak{D}_{k+1}$ and $\mathfrak{D}_{k-1}$.
\end{remark}

\begin{remark}\label{rem:511-ode}
	For ordinary differential equations, Corollary~\ref{cor:511-volterra} reduces to classical facts. If $Q_Vu=p(t)\,u(t)$, then $D_n(\nu)$ is, up to the sign, the Wronskian at $t=b$ of the fundamental system $y_0,\dots,y_{n-1}$, which is identically equal to $1$ by Liouville's formula. Hence $\lambda_0=\lambda_n=+\infty$, as pointed out in \cite[Remarks~4.2 and~4.4]{MR4840119}. If, moreover, $p$ is constant, then $G_V(t,s;\nu)=g(t-s;\nu)$, where $g(\cdot\,;\nu)$ is the Cauchy function of the equation $u^{(n)}-\nu\,p\,u=0$, and
	\begin{equation*}
	W(\nu)=\Big((-1)^j\,g^{(i+j)}(b-a;\nu)\Big)_{i,j=0}^{n-1},
	\end{equation*}
	so that, up to the sign, $D_m(\nu)$ is the Hankel determinant $\det\big(g^{(i+j)}(b-a;\nu)\big)_{i,j=0}^{m-1}$. For instance, for the equation $u^{(4)}-\nu u=0$ on $[0,1]$, we obtain $D_1(\nu)=g(1;\nu)$ and $D_2(\nu)=\pm\big(g(1;\nu)\,g''(1;\nu)-g'(1;\nu)^2\big)$, whose first zeros give $\lambda_1\approx950.88$ (the first eigenvalue of the $(3,1)$ problem) and $\lambda_2\approx500.56$ (the first eigenvalue of the clamped beam), in agreement with \cite[Section~4.1]{MR3459347}. In this way, for ordinary differential equations, our characterization reduces to the classical description of $(n-k,k)$ problems by means of determinants of solutions (see \cite{Coppel,Elias}) and agrees with the eigenvalue characterization obtained in \cite{MR3459347}.
\end{remark}

We now illustrate the previous results with two examples:%, which show two genuinely functional phenomena.

\begin{example}\label{ex:511-pantograph}
	Let $n=4$, $I=[0,1]$, and consider the proportional delay
	\begin{equation*}
	Qu(t)=u(t)+u(t/2),\qquad\text{that is,}\qquad r(t,s)=\chi_{(0,\infty)}(s-t)+\chi_{(0,\infty)}(s-t/2),
	\end{equation*}
	which is of Volterra type ($N=0$) and satisfies (H1) and (H2). The Green's function $G_V$ of the initial problem
	\begin{equation*}
	u^{(4)}(t)-\nu\,\big(u(t)+u(t/2)\big)=\sigma(t),\quad t\in[0,1],\qquad u(0)=u'(0)=u''(0)=u'''(0)=0,
	\end{equation*}
	is not elementary, but it can be computed, for instance, by means of the Neumann series of the corresponding Volterra operator, and the minors $D_m(\nu)$ of \eqref{eq:511-W} are then easily obtained. Their first zeros are
	\begin{equation*}
	D_1:\ \nu\approx-832.67,\qquad D_2:\ \nu\approx298.95,\qquad D_3:\ \nu\approx-195.23,\qquad D_4:\ \nu\approx234.27,
	\end{equation*}
	so that, by Corollary~\ref{cor:511-volterra},
	\begin{equation*}
	\lambda_0=+\infty,\qquad \lambda_1\approx832.67,\qquad \lambda_2\approx298.95,\qquad \lambda_3\approx195.23,\qquad \lambda_4\approx234.27.
	\end{equation*}
	Therefore, by Theorem~\ref{thm:511-main}, the intervals given by \eqref{eq:511-interval} for the three problems \eqref{eq:511-main} are the following:
	\begin{equation*}
	\begin{array}{lll}
		k=1: & -832.67<\lambda<298.95, & \text{bounded by }\lambda_1\text{ and }\lambda_2,\\[3pt]
		k=2: & -298.95<\lambda<195.23, & \text{bounded by }\lambda_2\text{ and }\lambda_3,\\[3pt]
		k=3: & -195.23<\lambda<234.27, & \text{bounded by }\lambda_3\text{ and }\lambda_4.
	\end{array}
	\end{equation*}
	These intervals can be confirmed by computing the corresponding Green's functions directly. By Theorem~\ref{thm:511-Lab}, in each of these intervals the corresponding Green's function is $(n-k,k)$-negative, and it is still nonpositive at the right endpoint. For $k=2$, it follows from \cite[Theorems~3.1 and~4.2 and Remark~4.1]{MR4840119} that it exists and is nonpositive if and only if $-298.95<\lambda\le195.23$. For comparison, for the ordinary differential equation $(-1)^{k+1}u^{(4)}-\lambda u=\sigma$, one has $\lambda_1=\lambda_3\approx950.88$, $\lambda_2\approx500.56$ and $\lambda_0=\lambda_4=+\infty$, so that the corresponding intervals are $(-950.88,500.56)$ for $k=1$ and $k=3$, and $(-500.56,950.88)$ for $k=2$.
	
	The most remarkable fact appears for $k=3$: the upper bound of the interval \eqref{eq:511-interval} is given by $\lambda_4$, the least positive eigenvalue of the final problem, which is smaller than $\lambda_2$. For ordinary differential equations this can never happen, since $D_4$ is a Wronskian and $\lambda_4=+\infty$ (see Remark~\ref{rem:511-ode}). Thus, the functional term does not only modify the values of the eigenvalues, but it also changes which of them determines the interval.
\end{example}

\begin{example}\label{ex:511-point}
	We now revisit, in a more general form, the fourth-order problem with a point term
	\begin{equation}\label{eq:511-point}
		\left\{
		\begin{aligned}
			u^{(4)}(t)+m\,u(t)+M\,u(\theta)=\sigma(t), \quad t\in I&=[0,1],\\[4pt]
			u(0)=u'(0)=u''(0)=u(1)&=0, 
		\end{aligned}
		\right.
	\end{equation}
	where $\theta\in(0,1)$ and $mM\ge0$. In this case $n=4$ and $k=1$. For $m\neq0$, Problem \eqref{eq:511-point} is of the form \eqref{eq:511-main} with $\lambda=-m$ and
	\begin{equation*}
	r(t,s)=\chi_{(0,\infty)}(s-t)+\mu\,\chi_{(0,\infty)}(s-\theta),\qquad \mu:=\frac{M}{m}\ge0,
	\end{equation*}
	that is, $Q_Vu=u$ and $Q_Fu=\mu\,u(\theta)$, with $N=1$, $\gamma_1\equiv\mu$ and $\mathcal{C}_1(u)=u(\theta)$. If $m=0$, one takes $r(t,s)=\chi_{(0,\infty)}(s-\theta)$ and $\lambda=-M$. Since the term $u(\theta)$ is not of Volterra type, the eigenvalue $\lambda_0$ of the initial problem may now be finite.
	
	The functional term has rank one. Hence, for fixed $m$, the eigenvalue condition $\mathfrak{D}_j=0$ of the problem
	\begin{equation*}
	u^{(4)}(t)+m\,u(t)+M\,u(\theta)=0,\quad t\in[0,1],\qquad B_ju=0,
	\end{equation*}
	is affine in $M$ and defines a curve $M=\hat\lambda_j(m)$, $j\in\{0,1,2\}$. All these curves can be expressed in terms of the Green's function $G_i(t,s)$ of the initial problem
	\begin{equation*}
	u^{(4)}(t)+m\,u(t)=\sigma(t),\quad t\in[0,1],\qquad u(0)=u'(0)=u''(0)=u'''(0)=0,
	\end{equation*}
	which is the Volterra problem \eqref{eq:511-VIP} with $Q_Vu=u$ and $\nu=-m$. Since the coefficient of the finite-rank part is now $-M$, the matrix \eqref{eq:511-bigW} reads
	\begin{equation}\label{eq:511-W5}
		\mathbb{W}=\left(
		\begin{array}{cccc|c}
			G_i(1,0) & \dfrac{\partial G_i}{\partial s}(1,0) & \dfrac{\partial^2G_i}{\partial s^2}(1,0) & \dfrac{\partial^3G_i}{\partial s^3}(1,0) & -M\displaystyle\int_0^1G_i(1,\tau)\,d\tau\\[10pt]
			\dfrac{\partial G_i}{\partial t}(1,0) & \dfrac{\partial^2G_i}{\partial t\,\partial s}(1,0) & \dfrac{\partial^3G_i}{\partial t\,\partial s^2}(1,0) & \dfrac{\partial^4G_i}{\partial t\,\partial s^3}(1,0) & -M\displaystyle\int_0^1\dfrac{\partial G_i}{\partial t}(1,\tau)\,d\tau\\[10pt]
			\dfrac{\partial^2G_i}{\partial t^2}(1,0) & \dfrac{\partial^3G_i}{\partial t^2\,\partial s}(1,0) & \dfrac{\partial^4G_i}{\partial t^2\,\partial s^2}(1,0) & \dfrac{\partial^5G_i}{\partial t^2\,\partial s^3}(1,0) & -M\displaystyle\int_0^1\dfrac{\partial^2G_i}{\partial t^2}(1,\tau)\,d\tau\\[10pt]
			\dfrac{\partial^3G_i}{\partial t^3}(1,0) & \dfrac{\partial^4G_i}{\partial t^3\,\partial s}(1,0) & \dfrac{\partial^5G_i}{\partial t^3\,\partial s^2}(1,0) & \dfrac{\partial^6G_i}{\partial t^3\,\partial s^3}(1,0) & -M\displaystyle\int_0^1\dfrac{\partial^3G_i}{\partial t^3}(1,\tau)\,d\tau\\[10pt]
			\hline
			G_i(\theta,0) & \dfrac{\partial G_i}{\partial s}(\theta,0) & \dfrac{\partial^2G_i}{\partial s^2}(\theta,0) & \dfrac{\partial^3G_i}{\partial s^3}(\theta,0) & -1-M\displaystyle\int_0^1G_i(\theta,\tau)\,d\tau
		\end{array}
		\right).
	\end{equation}
	In the upper left $4\times4$ block, the rows correspond to the derivatives with respect to $t$ at $t=1$ and the columns to the derivatives with respect to $s$ at $s=0$, while the last row and the last column come from the point term $M\,u(\theta)$. The curves $\hat\lambda_0$, $\hat\lambda_1$ and $\hat\lambda_2$ are the values of $M$ for which the principal minors of \eqref{eq:511-W5} formed by the last row and column together with the first $0$, $1$ and $2$ rows and columns, respectively, vanish (the remaining minors give $\hat\lambda_3$ and $\hat\lambda_4$, which are not needed for $k=1$). Since these minors are affine in $M$, we obtain
	\begin{equation}\label{eq:511-hat}
		\hat\lambda_0(m)=-\frac{1}{\displaystyle\int_0^1G_i(\theta,s)\,ds},\qquad \hat\lambda_1(m)=\frac{G_i(1,0)}{G_i(\theta,0)\displaystyle\int_0^1G_i(1,s)\,ds-G_i(1,0)\displaystyle\int_0^1G_i(\theta,s)\,ds},
	\end{equation}
	while $\hat\lambda_2(m)$ is the unique value of $M$ for which
	\begin{equation*}
	\det\begin{pmatrix}
		G_i(1,0) & \dfrac{\partial G_i}{\partial s}(1,0) & -M\displaystyle\int_0^1G_i(1,\tau)\,d\tau\\[10pt]
		\dfrac{\partial G_i}{\partial t}(1,0) & \dfrac{\partial^2G_i}{\partial t\,\partial s}(1,0) & -M\displaystyle\int_0^1\dfrac{\partial G_i}{\partial t}(1,\tau)\,d\tau\\[10pt]
		G_i(\theta,0) & \dfrac{\partial G_i}{\partial s}(\theta,0) & -1-M\displaystyle\int_0^1G_i(\theta,\tau)\,d\tau
	\end{pmatrix}=0.
	\end{equation*}
	All the entries of \eqref{eq:511-W5} are explicit, since $G_i(t,s)=g(t-s)$ for $0\le s\le t\le1$ and $G_i(t,s)=0$ otherwise, where
	\begin{equation*}
	g(t)=\left\{
	\begin{array}{ll}
		\dfrac{\cosh(\kappa t)\sin(\kappa t)-\sinh(\kappa t)\cos(\kappa t)}{4\kappa^3}, & \text{if } m=4\kappa^4>0,\\[10pt]
		\dfrac{t^3}{6}, & \text{if } m=0,\\[10pt]
		\dfrac{\sinh(\kappa t)-\sin(\kappa t)}{2\kappa^3}, & \text{if } m=-\kappa^4<0.
	\end{array}
	\right.
	\end{equation*}
	By Theorem~\ref{thm:511-main}, $\lambda_j$ is the first positive value of $\lambda$ for which the point $\big((-1)^{j+1}\lambda,(-1)^{j+1}\mu\lambda\big)$ lies on the curve $M=\hat\lambda_j(m)$. For the values of $\theta$ considered below, the functions $\hat\lambda_0$, $\hat\lambda_1$ and $\hat\lambda_2$ are decreasing in $m$ on the intervals where they define the boundary (as can be checked from their explicit expressions), so that each ray $M=\mu m$ meets each of these curves at most once in the corresponding quadrant. Therefore, \eqref{eq:511-interval} is equivalent to
	\begin{equation*}
	\max\{\hat\lambda_0(m),\hat\lambda_2(m)\}<M<\hat\lambda_1(m),\qquad -m_2<m<m_1,\quad mM\ge0,
	\end{equation*}
	where $m_1\approx950.88$ and $m_2\approx500.56$ are given in Remark~\ref{rem:511-ode}. %We note that, unlike the approach based on the Green's function of the initial problem with the point term, the functions $\mathfrak{D}_j$ are defined for all values of the parameters, so that no continuity argument is needed at the points where that initial problem is resonant.
	
\begin{figure}[H]
	\centering
	\begin{minipage}{0.49\textwidth}
		\centering
		\includegraphics[width=\textwidth]{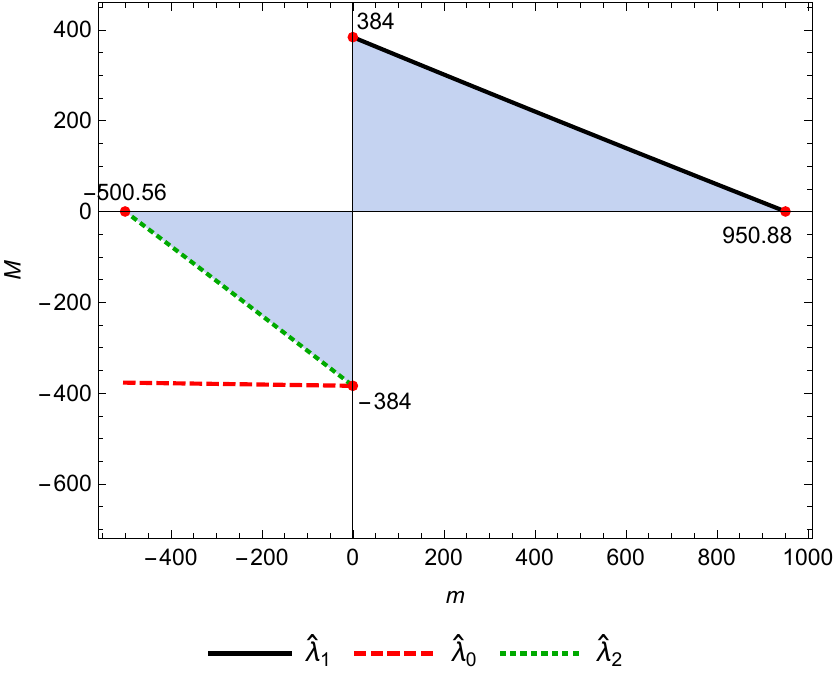}\\[2pt]
		(a) $\theta=1/2$
	\end{minipage}\hfill
	\begin{minipage}{0.49\textwidth}
		\centering
		\includegraphics[width=\textwidth]{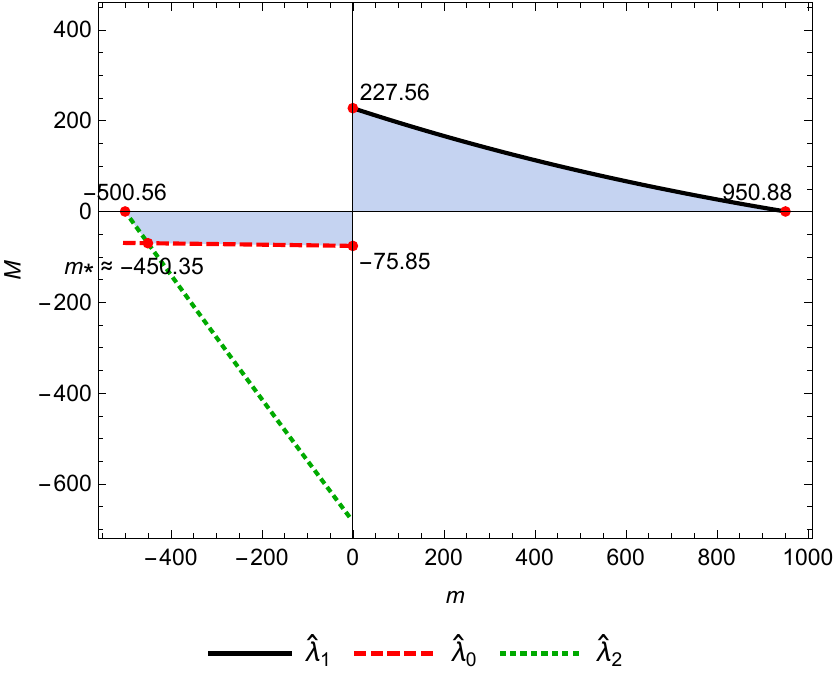}\\[2pt]
		(b) $\theta=3/4$
	\end{minipage}
	\caption{Region given by \eqref{eq:511-interval}, within the quadrants $mM\ge0$, for Problem \eqref{eq:511-point}, with (a) $\theta=1/2$ and (b) $\theta=3/4$. The Green's function is $(3,1)$-negative inside this region and nonpositive on its lower boundary. In (b), for $m^*<m\le0$, with $m^*\approx-450.35$, the lower boundary is given by $\hat\lambda_0$, the eigenvalue of the initial problem.}
	\label{fig:511-theta}
\end{figure}

	For $m=0$, the three eigenvalues can be computed by hand, and we obtain the explicit interval
	\begin{equation}\label{eq:511-m0}
		\max\left\{-\frac{24}{\theta^4},\,-\frac{24}{\theta^2(1-\theta)^2}\right\}<M<\frac{24}{\theta^3(1-\theta)}.
	\end{equation}
	For $\theta=1/2$, \eqref{eq:511-m0} reads $-384<M<384$, and the whole region is the one displayed in Figure~\ref{fig:511-theta}(a). For $M=0$, it coincides with the one obtained in \cite[Section~4.1]{MR3459347}. In this case, $\hat\lambda_0$ and $\hat\lambda_2$ coincide at $m=0$ and $\hat\lambda_0<\hat\lambda_2$ for $-m_2<m<0$, so that the eigenvalue of the initial problem does not determine the region.
	
	The situation is different for $\theta>1/2$. Since $24/\theta^4<24/\big(\theta^2(1-\theta)^2\big)$ if and only if $\theta>1/2$, the lower bound in \eqref{eq:511-m0} is given by $\hat\lambda_0$, and the same holds for a whole interval of values of $m$. For instance, for $\theta=3/4$ we have $\hat\lambda_0(m)>\hat\lambda_2(m)$ for $m^*<m\le0$, with $m^*\approx-450.35$, and the region given by \eqref{eq:511-interval} is the one displayed in Figure~\ref{fig:511-theta}(b). Therefore, for $\theta>1/2$, the eigenvalue of the initial problem, which is infinite for every ordinary differential equation and for every functional term of Volterra type (Corollary~\ref{cor:511-volterra}), determines part of the boundary of this region. Note that, in this case, it reduces this region considerably: at $m=0$, the lower bound is $-24/\theta^4\approx-75.85$, while $\hat\lambda_2(0)\approx-682.67$.
\end{example}

%\begin{figure}[ht]
%	\centering
%	\includegraphics[width=0.6\textwidth]{regionnova.pdf}
%	\caption{Region, within the quadrants $mM\ge0$, where the Green's function of Problem \eqref{eq:511-point} with $\theta=3/4$ is negative. For $m^*<m\le0$, with $m^*\approx-450.35$, the lower boundary is given by $\hat\lambda_0$, the eigenvalue of the initial problem.}
%	\label{fig:511-theta}
%\end{figure}

\begin{remark}\label{rem:511-scope}
	Theorem~\ref{thm:511-main} applies to a wide class of functional terms. The Volterra part $Q_V$ may include, among others:
	\begin{itemize}
		\item terms $p(t)\,u(\alpha(t))$, with $p\ge0$ and $\alpha:I\to I$ measurable such that $\alpha(t)\le t$, which cover delays (with null initial function), proportional delays $\alpha(t)=qt$ with $q\in(0,1)$, and piecewise constant arguments such as $\alpha(t)=[t]$;
		\item Volterra integral terms $\int_a^tK(t,s)\,u(s)\,ds$ with $K\ge0$.
	\end{itemize}
	The finite-rank part $Q_F$ may include point evaluations $\mu_p\,u(\theta_p)$, with $\mu_p\ge0$, and degenerate kernels, that is, terms of the form $\varphi(t)\int_a^b\xi(s)\,u(s)\,ds$ with $\varphi\,\xi\ge0$. In all these cases, the three eigenvalues $\lambda_{k-1}$, $\lambda_k$ and $\lambda_{k+1}$ are obtained from the Green's function $G_V$ of an initial problem with empty spectrum, and the constant sign region follows from Theorem~\ref{thm:511-Lab}. By means of the change of variable $t\mapsto a+b-t$, the same results hold for advanced arguments, replacing the initial problem by the final one (see Remark~\ref{finalespectral}); in that case, $\lambda_n=+\infty$, while $\lambda_0$ may be finite. Finally, we note that condition (H2), which is required in \cite{MR4840119} when $k=n-1$ or $k=1$, excludes point evaluations at $t=a$ or at $t=b$, respectively. For the other values of $k$, such evaluations are allowed, and the derivatives in \eqref{eq:511-fund} must then be computed as in Remark~\ref{respuestadelta}.
\end{remark}

\section{Concluding remarks}
We have shown that, by encoding the boundary conditions as Dirac delta distributions, linear nonlocal problems for the class of functional differential equations considered in this paper can be reduced to an initial, final or periodic problem together with an $n \times n$ linear system. This yields explicit Green's functions and fundamental solutions, written only in terms of the Green's function of the reference problem, and a spectral characterization in terms of a finite determinant, which, combined with results such as those of \cite{MR4840119}, allows one to determine constant sign regions of Green's functions. 

A natural continuation of this work is the study of the associated nonlinear problems. Once the spectrum and, in some cases, the constant sign regions of the Green's function are known, the results of this paper provide the starting point for applying classical tools from fixed point and degree theory (see, e.g., \cite{MR816732, MR525202}) to obtain existence and multiplicity of solutions, including constant sign solutions.

\section*{Declaration of generative AI and AI-assisted technologies\\ in the manuscript preparation process}
During the preparation of this work the authors used Claude (Anthropic) in order to check computations and some arguments, to suggest improvements to the wording and presentation, particularly in the abstract and the introduction, and to help write the Mathematica code used to produce Figure \ref{fig:511-theta}. The mathematical ideas and results are the authors' own. After using this tool, the authors reviewed and edited the content as needed and take full responsibility for the content of the published article.

\section*{Declarations}
\noindent\textbf{Competing interests.} The authors declare that they have no competing interests.

\noindent\textbf{Data availability.} Data sharing is not applicable to this article as no datasets were generated or analysed during the current study.

\section*{Acknowledgements}
Project PID2025-169849NB-I00 funded by MICIU/AEI/\allowbreak 10.13039/501100011033, and Project ED431C 2023/12 funded by Xunta de Galicia (Spain). 

P.C.-F. would like to express her gratitude to the Spanish Ministry of Science, Innovation and Universities for financial support (Grant reference FPU 23/02202).

\bibliography{bibno} % Reemplaza "referencias" con el nombre de tu archivo .bib (sin la extensión)
\bibliographystyle{spmpsciper}
\markboth{BIBLIOGRAFÍA}{}

\end{document}